\documentclass[11pt,reqno]{amsart}
\usepackage[T1]{fontenc}
\usepackage{lmodern,amssymb,mathtools,booktabs,microtype}
\usepackage[letterpaper,textwidth=6.25in,textheight=8.98in,centering]{geometry}
\usepackage{tikz}
\usetikzlibrary{arrows.meta,positioning,calc,shapes.geometric,cd,decorations.pathreplacing}
\definecolor{rulingblue}{RGB}{49,89,118}
\definecolor{rulingrose}{RGB}{139,67,90}
\usepackage{placeins}
\usepackage[hidelinks,pdfusetitle]{hyperref}
\hypersetup{pdftitle={Hilbert's 14th problem for G\unichar{8336}\space\texttimes\space G\unichar{8336}},pdfauthor={Jenia Tevelev}}
\newtheorem{theorem}{Theorem}[section]
\newtheorem{lemma}[theorem]{Lemma}
\newtheorem{proposition}[theorem]{Proposition}
\newtheorem{corollary}[theorem]{Corollary}
\newtheorem{conjecture}[theorem]{Conjecture}
\theoremstyle{definition}

\newtheorem{definition}[theorem]{Definition}

\theoremstyle{remark}

\numberwithin{equation}{section}
\DeclareMathOperator{\Cox}{Cox}
\DeclareMathOperator{\Cl}{Cl}
\newcommand{\GGa}{\mathbf G_a}
\newcommand{\Ga}{\mathbb G_a}
\allowdisplaybreaks[1]
\title[Hilbert's 14th problem for $\Ga\times\Ga$]{Hilbert's 14th problem for $\GGa\times\GGa$}
\author{Jenia Tevelev}
\address{Department of Mathematics and Statistics, University of Massachusetts Amherst, Amherst, MA 01003, USA}
\email{tevelev@umass.edu}
\date{December 2, 2026}
\begin{document}
\begin{abstract}
We give an example of a linear action of the two-dimensional additive group for which the ring of invariant polynomial functions is not finitely generated.
\end{abstract}
\maketitle

\section{Introduction}
We work over $\mathbb C$.
Take a linear action of an algebraic group $G$ 
on~$\mathbb C^m$.
One of the variants of 
Hilbert's 14th problem is to ask whether the ring
of invariant polynomial functions $\mathbb C[z_1,\ldots,z_m]^G$ is finitely generated.
Let $\Ga$ be the additive group.
Weitzenb\"ock proved that every linear action of $\Ga$ has a finitely
generated ring of invariants~\cite[Satz~2]{W}. Nagata constructed a linear
action of $\Ga^{13}$ such that 
the ring of invariants is not finitely generated~\cite{N}.
Mukai showed that Nagata's construction works for $\Ga^3$ and asked,
{\em ``Is the invariant ring $\mathbb C[z_1,\ldots,z_m]^G$ of a linear action of the
2-dimensional additive group $G=\Ga\times\Ga$ finitely generated?''}~\cite[Problem~2]{M}.
Freudenburg constructed a linear action of the semidirect product $\Ga^4\rtimes\Ga$
on $\mathbb A^{11}$ whose invariant ring is not finitely generated
\cite[Theorem~4.1]{F2}. He also asked, {\em ``Is the invariant ring of a linear $\Ga^2$-action on $\mathbb A^n$ always finitely generated?''}~\cite[Question~1]{F2}.
Mukai proved finite generation for a general
action of $\Ga^2$ of Nagata type \cite{MADE}.
Another proof, with explicit generators
of the ring of invariants, was given by 
Castravet and Tevelev \cite[Theorem~1.1]{CT}, who
observed, {\em ``Of~course, it is
possible that the algebra of invariants of $\Ga^2$ is not finitely generated
for actions more complicated than Nagata actions'' }\cite[p.~1480]{CT}.
In fact, my experiments with computer algebra
suggested several very simple candidates for such a counterexample. 

Let $N_r$ be the nilpotent Jordan block of size $r$ with ones above the diagonal.
Two of the potential counterexamples arise from the pairs of matrices $(N_6,N_6^2)$ and $(N_5\oplus N_2,N_5^2\oplus 0)$:
\begingroup
\small
\setlength{\arraycolsep}{1.7pt}
\renewcommand{\arraystretch}{0.84}
\begin{equation}\label{eq:jordan-pairs}
\begin{array}{@{}c@{\quad}c@{\qquad}c@{\quad}c@{}}
N_6 & N_6^2 & N_5\oplus N_2 & N_5^2\oplus 0\\[2pt]
\begin{pmatrix}
0&1&0&0&0&0 \\
0&0&1&0&0&0 \\
0&0&0&1&0&0 \\
0&0&0&0&1&0 \\
0&0&0&0&0&1 \\
0&0&0&0&0&0
\end{pmatrix}
&
\begin{pmatrix}
0&0&1&0&0&0 \\
0&0&0&1&0&0 \\
0&0&0&0&1&0 \\
0&0&0&0&0&1 \\
0&0&0&0&0&0 \\
0&0&0&0&0&0
\end{pmatrix}
&
\begin{pmatrix}
0&1&0&0&0&0&0 \\
0&0&1&0&0&0&0 \\
0&0&0&1&0&0&0 \\
0&0&0&0&1&0&0 \\
0&0&0&0&0&0&0 \\
0&0&0&0&0&0&1 \\
0&0&0&0&0&0&0
\end{pmatrix}
&
\begin{pmatrix}
0&0&1&0&0&0&0 \\
0&0&0&1&0&0&0 \\
0&0&0&0&1&0&0 \\
0&0&0&0&0&0&0 \\
0&0&0&0&0&0&0 \\
0&0&0&0&0&0&0 \\
0&0&0&0&0&0&0
\end{pmatrix}
\end{array}
\end{equation}
\endgroup
The matrices in each pair $(D,E)$ are commuting nilpotent endomorphisms.
The corresponding linear action of $\Ga^2$ is given by exponentiation
$(s,t)\mapsto\exp(sD+tE)$. 
We let the matrices act on the spaces of linear forms
in the ordered bases $x_0,\ldots,x_5$ and $x_0,\ldots,x_4,y_0,y_1$,
respectively. Let
$$\mathcal{A}={\mathbb C[x_0,\ldots,x_4,y_0,y_1]}^{\Ga^2}
\quad\hbox{\rm and}\quad
\widetilde{\mathcal{A}}={\mathbb C[x_0,\ldots,x_5]}^{\Ga^2}.$$ 

\begin{theorem}\label{thm:invariants}
The invariant ring $\mathcal{A}$ is not finitely generated as a $\mathbb C$-algebra.
\end{theorem}

The rings arising in Hilbert's 14th problem have a well-known interpretation, due to Zariski~\cite{Zariski},
as rings of rational functions on a normal projective variety, with poles allowed
only along a fixed divisor~\cite[\S2, p.~442]{Samuel}. For actions of Nagata type, Mukai
identified the invariant ring with the Cox ring of a blowup of projective
space \cite[\S2]{M}. Castravet and Tevelev used this
identification to find generators of the ring of invariants
\cite[Theorems~1.1 and~1.2]{CT}, and
Totaro used it to construct counterexamples over every field
\cite[Theorems~0.1 and~2.1]{To}.

Both rings $\mathcal{A}$ and $\widetilde{\mathcal{A}}$
are isomorphic to Cox rings of projective surfaces.

\begin{definition}\label{wetgwtgwtegwetghwetg}
Take homogeneous coordinates
$[U:V:W]$ on $\mathbb P(1,3,4)$. On~the affine chart $U\ne0$,
write $v=V/U^3$ and $w=W/U^4$. Let $X$ be the weighted blowup of $\mathbb P(1,3,4)$ at
the following two smooth points, with the indicated local parameters and weights.
\begin{equation}\label{eq:centers}
\begin{array}{lcc}
\toprule
 \text{Center}&\text{Parameters}&\text{Weights}\\
\midrule
 q=[1:0:0] &(v,w)&(3,4)\\
 p=[1:1:1] &(v-1,w^3-v^4)&(1,3)\\
\bottomrule
\end{array}
\end{equation}
\end{definition}

\begin{theorem}\label{thm:main}
There is a $\mathbb Z^3$-graded isomorphism $\mathcal{A}\simeq\Cox(X)$.
Let $E_p,E_q$ be the exceptional divisors over $p,q$, respectively,
and let $H$ be the strict transform of $U=0$.
The Weil divisor 
\begin{equation}\label{eq:nef-divisor}
 D=5H-2E_p-3E_q
\end{equation}
is nef and has square zero. For every positive integer $m$, we have
$H^0(X,\mathcal O_{X}(mD))=0$.
\end{theorem}

Theorem~\ref{thm:invariants} now follows by the standard argument.

\begin{proof}[Proof of Theorem~\ref{thm:invariants}]
The surface $X$ has cyclic quotient singularities, and $H,E_p,E_q$ form a basis of
$\Cl(X)$ (Lemma~\ref{lem:weighted-linear-system}).
Since \(X\) is rational and \(\mathbb Q\)-factorial, \(\operatorname{Cl}(X)_{\mathbb Q}=N^1(X)_{\mathbb Q}\). In~particular, \(\rho(X)=3\). 
Since $D$ is nef, it lies in the pseudoeffective cone. 
If the pseudoeffective cone of $X$ were polyhedral, 
it would be generated by finitely many negative curves
\cite[Proposition~2.3(2)]{CLTU}. The class of $D$ is rational,
so it would be a nonnegative rational combination of the classes of these curves.
Clearing denominators would give an effective divisor in $|mD|$ for some $m>0$,
contrary to Theorem~\ref{thm:main}. Thus the pseudoeffective cone is not polyhedral.
This implies that the Cox ring $\mathcal{A}\simeq\Cox(X)$ is not finitely generated~\cite[p.~2]{CLTU}.
\end{proof}

A similar interpretation of the ring of invariants is available
in the six-variable case.
Take homogeneous coordinates
$[U:V:W]$ on $\mathbb P(3,4,5)$. 
Let $\tilde{X}$ be the weighted blowup of $\mathbb P(3,4,5)$ at 
$[1:1:1]$ with weights $(3,4)$ in the local parameters $a=V^2/(UW)-1$ and $b=V^5/W^4-1$.

\begin{proposition}\label{prop:six-cox}
There is a $\mathbb Z^2$-graded isomorphism $\widetilde{\mathcal{A}}\simeq\Cox(\tilde{X})$.
\end{proposition}

\begin{conjecture}\label{conj:six-vanishing}
Let $E$ be the exceptional divisor and let $H$ be the pullback
of the degree-one class, represented by the divisor $(V=0)-(U=0)$.
We have
\begin{equation}\label{eq:six-vanishing}
 H^0\!\left(\tilde{X},\mathcal O_{\tilde{X}}\!\left(
 dH-\bigl(\lfloor d/\sqrt5\rfloor+1\bigr)E\right)\right)=0 
  \qquad\text{for every integer }d\ge1.
\end{equation}
\end{conjecture}

If \eqref{eq:six-vanishing} holds, then $H-E/\sqrt5$ spans an irrational
boundary ray of the closed effective cone of $\tilde X$, so $\Cox(\tilde X)$
is not finitely generated (see \S\ref{sec:six-cox}).
I checked by computer that the vanishing in \eqref{eq:six-vanishing} holds in the range $1\le d\le1040$. If the conjecture is true, six is the smallest possible number of variables in a counterexample. We will show in Theorem~\ref{thm:small-actions} thaf
every linear action of $\Ga^2$ in dimension at most five has a finitely
generated invariant ring.

In my note on OpenAI's proof of the Nagata conjecture \cite[Theorem~1.1]{OpenAINagata},
I proved the valuative Nagata conjecture of
Dumnicki, Harbourne, K\"uronya, Ro\'e and Szemberg \cite[Conjecture~4.3]{DHKRS}.
Let $S\to\mathbb P^2$ be the weighted blowup at a point with coprime
weights $a,b>0$ satisfying $b/a\ge9$
and a {\em very general} choice of local parameters.
 As in Conjecture~\ref{conj:six-vanishing},
write $H$ for the pullback of the degree-one class and $E$ for the
exceptional divisor. By \cite[Theorem~C]{TevelevNagata},
\begin{equation}\label{eq:plane-vanishing}
 H^0\!\left(S,\mathcal O_S\!\left(
 dH-\bigl(\lfloor d\sqrt{ab}\rfloor+1\bigr)E\right)\right)=0
 \qquad\text{for every integer }d\ge1.
\end{equation}
In particular, the Cox ring $\Cox(S)$ is not
finitely generated and the closed effective cone of
$S$ has an irrational boundary ray if $\sqrt{ab}$ is irrational.
My initial goal was to try to adapt this argument. However,
while \eqref{eq:six-vanishing} and \eqref{eq:plane-vanishing} appear analogous, the local parameters on $\tilde{X}$ and $X$ are fixed, and I did not succeed in applying the argument to either surface. 

In a strange turn of events, I found a more classical approach by adapting
Mumford's  example of a ruled
surface carrying a divisor of square zero and positive degree on every
curve \cite[Letter~25]{Mumford}. More precisely, I adapted Hartshorne's proof that uses a vector bundle of rank two
and degree zero all of whose symmetric powers are stable
\cite[Example~10.6]{H}. 
The~following theorem gives an application  of these techniques to birational geometry.
Let $E$ be a stable vector bundle of rank two on a smooth projective
curve $C$ of genus $g\ge1$. Write~$S=\mathbb P_C(E)$ for its projective bundle
of lines, $L=-K_{S/C}$, and $F$ for the fiber over a point $u\in C$.
For $g\ge2$, the Narasimhan--Seshadri theorem provides the
ruled surface $S\to C$ with a flat
structure with irreducible projective unitary monodromy representation
$\rho\colon\pi_1(C,u)\to\operatorname{PU}(2)$
\cite[Theorem~2]{NS}. 
For $g=1$, the image of the monodromy
is the Klein four group \cite[Proposition~3.1]{LM}. 

\begin{theorem}\label{thm:ordinary}
The classes $L$ and $F$ generate both the nef and pseudoeffective cones
of $S$, with 
$$
F^2=L^2=0\quad\hbox{\rm and}\quad L\cdot F=2.
$$
Let $O\subset F$ be a finite $\rho$-orbit. Parallel transport of $O$
along any path in $C$ from $u$ to $v$ gives the same subset of the fiber over $v$,
since monodromy preserves $O$. These subsets form a smooth irreducible
multisection $\Sigma_O$, étale of degree $d=|O|$ over $C$, with
\begin{equation}\label{eq:orbit-multisection-class}
 \Sigma_O\sim_{\mathbb Q}\frac{d}{2}L.
\end{equation}
These are precisely the irreducible
curves of $L$-degree $0$.
Let $H$ be the closure of
$\operatorname{im}\rho\subset \operatorname{PU}(2)$ in the usual topology of $\operatorname{PU}(2)$. The possibilities for $H$, up to conjugacy, are
\[
\begin{tabular*}{\linewidth}{@{\extracolsep{\fill}}lll@{}}
\toprule
$H$ & Multisections of $L$-degree zero & $L$ semiample\\
\midrule
$D_n$ $(n\ge2)$, $A_4$, $S_4$, $A_5$ & one for each orbit & yes\\
$\operatorname{O}(2)$ & a unique bisection & no\\
$\operatorname{PU}(2)$ & none & no\\
\bottomrule
\end{tabular*}
\]
The ring
$R(L,F)=\bigoplus_{a,b\ge0} H^0(S,\mathcal O_S(aL+bF))$
is finitely generated exactly when $H$ is finite.
\end{theorem}

We don't claim any originality.
The
nefness criterion is due to Miyaoka \cite[Theorem~3.1]{Miyaoka}.
Nakayama proved
that for any relatively minimal ruled surface, $-K_{S/C}$ is semiample if and only if a finite
étale base change trivializes the projective bundle \cite[Theorem~8]{Nakayama}. 

The surface in the seven-variable example comes from a bundle on
$\mathbb P^1$ with parabolic structure at three points. We describe the
construction for any number of marked points.
Let $E$ be a rank-two vector bundle on $\mathbb P^1$. At distinct points
$t_i\in\mathbb P^1$, choose lines $P_i\subset E_{t_i}$. Give $P_i$ weight
$\alpha_i=p_i/q_i\in(0,1)$ in lowest terms and give the quotient line $E_{t_i}/P_i$
weight~zero. Let $\mathcal P^1$ be the orbifold projective line with a stabilizer of
order $q_i$ at $t_i$. These parabolic data determine a vector bundle
$\mathcal E$ on $\mathcal P^1$ \cite[Propositions~4.1 and~4.4]{Boden}.
Let $Y$ be the coarse moduli space of the corresponding bundle of lines
$\mathcal Y=\mathbb P_{\mathcal P^1}(\mathcal E)$. Write $c\colon\mathcal Y\to Y$
for the coarse moduli map and put
\[
L=c_*(-K_{\mathcal Y/\mathcal P^1}).
\]
Fix $u\in U=\mathbb P^1\setminus\{t_i\}$ and let $F$ be the fiber of $Y\to\mathbb P^1$ over $u$.
The parabolic degree of $E$ is $\deg_{\rm par}E=\deg E+\sum_i\alpha_i$.
A line subbundle $M\subset E$ defines a section of $\mathbb P(E)$
through $P_i$ exactly when $M_{t_i}=P_i$. The parabolic bundle is called stable
if every line subbundle $M$ satisfies
\begin{equation}\label{eq:parabolic-stability}
 \deg_{\rm par}M=\deg M+\sum_{M_{t_i}=P_i}\alpha_i
      <\tfrac12\deg_{\rm par}E .
\end{equation}
Under the correspondence with vector bundles on $\mathcal P^1$, parabolic
subbundles correspond to subbundles of $\mathcal E$
\cite[Propositions~4.4--4.5]{Boden}, and parabolic degree equals
degree on $\mathcal P^1$ \cite[Theorem~4.3]{Borne}. Thus parabolic stability is
precisely slope stability on the orbifold. 

By Boden's orbifold form of the
Mehta--Seshadri theorem \cite[Theorem~5.1]{Boden}
(cf.\ \cite[Theorem~4.1(2) and Remark~4.3]{MS}), the projective bundle
$\mathcal Y\to\mathcal P^1$ of a stable parabolic bundle has irreducible
projective unitary monodromy
$\rho\colon\pi_1^{\rm orb}(\mathcal P^1,u)\to\operatorname{PU}(2)$.
As before, let $H$ be the topological closure of its image.

\begin{theorem}\label{thm:trichotomy}
For a stable parabolic bundle, the classes $F$ and $L$
generate both the nef and pseudoeffective cones of $Y$ and satisfy
\begin{equation}\label{werwerfgwergwergq}
F^2=L^2=0\quad\hbox{\rm and}\quad F\cdot L=2.
\end{equation}
Let $O\subset F$ be a finite $\rho$-orbit. Parallel transport of $O$
along any path in $U$ from $u$ to $v$ gives the same subset $O_v$ of the fiber over $v$,
since monodromy preserves $O$. The closure of $\bigcup_{v\in U}O_v$
in $Y$ is an irreducible multisection $\Sigma_O$ of degree $d=|O|$, with
$\Sigma_O\sim_{\mathbb Q}\tfrac d2L$. These are precisely the
irreducible curves of $L$-degree zero. The possibilities for
$H$, the multisections, and the semiampleness of $L$ are as in Theorem~\ref{thm:ordinary}:
\[
\begin{tabular*}{\linewidth}{@{\extracolsep{\fill}}lll@{}}
\toprule
$H$ & Multisections of $L$-degree zero & $L$ semiample\\
\midrule
$D_n$ $(n\ge2)$, $A_4$, $S_4$, $A_5$ & one for each orbit & yes\\
$\operatorname{O}(2)$ & a unique bisection & no\\
$\operatorname{PU}(2)$ & none & no\\
\bottomrule
\end{tabular*}
\]
The Cox ring of $Y$
is finitely generated exactly when $H$ is finite.
\end{theorem}

The description of the cones is the rank-two case of \cite[Corollary~3.10 and Theorem~3.14]{BBM}.

The paper is organized as follows.
We prove Theorems~\ref{thm:ordinary} and~\ref{thm:trichotomy} in \S\ref{sec:parabolic}.
In \S\ref{sec:three-flags} we give the stability criterion and compute $H$
for three distinct parabolic lines with arbitrary rational weights.
We construct the contraction~$h\colon \vphantom{\tilde X}X\to Y$ for the choice of parabolic weights $1/4,1/3,1/3$
and prove
Theorem~\ref{thm:main} in~\S\ref{sec:ruling}.
In \S\ref{sec:cox} we identify the invariant rings with the Cox rings.
In \S\ref{sec:small-actions} we prove that every linear action of $\Ga^2$ on $\mathbb C^k$ for $k\le 5$ has a finitely generated invariant ring.

\subsection*{Acknowledgments}
I was partially supported by NSF grant DMS-2401387 and by OpenAI's
ChatGPT for Academic Researchers program. I used ChatGPT Astra in the
OpenAI workspace to develop and test proof ideas, search the literature,
run computer algebra calculations, edit the manuscript, and prepare
the illustrations. I am solely responsible for any remaining errors.

\section{Proofs of Theorems~\ref*{thm:ordinary} and~\ref*{thm:trichotomy}}\label{sec:parabolic}

\subsection{Proof of Theorem~\ref*{thm:ordinary}}\label{sec:ordinary-proof}

\enlargethispage{2\baselineskip}
Write $f\colon S=\mathbb P_C(E)\to C$ for the bundle of lines and put
$\eta=c_1(\mathcal O_S(1))$. The tautological line subbundle
$\mathcal O_S(-1)\subset f^*E$ and its quotient line bundle have first Chern
classes $-\eta$ and $f^*c_1(E)+\eta$, respectively. By the Whitney sum formula,
$-\eta(f^*c_1(E)+\eta)=f^*c_2(E)=0$ since $C$ is a curve.
Thus $\eta^2+\eta\,f^*c_1(E)=0$. The relative tangent bundle
$T_{S/C}=\mathcal O_S(2)\otimes f^*\det E$ gives $L=2\eta+f^*c_1(E)$,
so $L^2=0$ and $L\cdot F=2$. Distinct fibers are numerically equivalent
and disjoint, so $F^2=0$.

The projective bundle formula gives
$\operatorname{Pic}(S)=\mathbb Z[\mathcal O_S(1)]\oplus f^*\operatorname{Pic}(C)$.
Pullbacks of line bundles of degree zero are numerically trivial. Thus $L$
and $F$ form a basis of $N^1(S)_{\mathbb Q}$. Intersecting with $L$ and
$F$ gives, for every divisor $D$,
\begin{equation}\label{eq:flat-curve-class}
 2[D]=(D\cdot L)F+(D\cdot F)L
 \qquad\text{in }N^1(S)_{\mathbb Q}.
\end{equation}
In particular, $D^2=(D\cdot F)(D\cdot L)$.

\begin{lemma}\label{lem:relative-nefness}
The classes $L$ and $F$ span the nef and pseudoeffective cones of $S$.
\end{lemma}

\begin{proof}
Since $S$ parametrizes lines in $E$, we apply Miyaoka's theorem
\cite[Theorem~3.1]{Miyaoka} to the semistable bundle $E^\vee$.
In rank two, the nef cone and the closed cone of curves are both generated
by $F$ and the normalized tautological class $\eta-\mu(E^\vee)F=\tfrac12L$.
On the surface $S$ the closed cone of curves is the pseudoeffective cone of divisors.
\end{proof}

\begin{lemma}\label{qwrfqwrfqwfqwf}
Finite $\rho$-orbits $O$ correspond to irreducible curves $D$ of $L$-degree zero.
\end{lemma}

\begin{proof}
Parallel transport identifies the pullback of the flat ruling $S\to C$ to the universal cover
$\widetilde C$ with $\widetilde C\times F$. For a finite $\rho$-orbit
$O\subset F$, the product $\widetilde C\times O$ descends to a smooth,
connected multisection $\Sigma_O$, étale of degree $|O|$ over $C$ (see \cite[\S2.2]{LM}).

Let $D$ be an irreducible curve with $D\cdot L=0$. Since $L$ has
positive degree on every fiber, $D$ dominates $C$. Write $d=D\cdot F$.
The divisor $2D-dL$ has fiber degree zero, so its line bundle is a pull-back from
$C$ by the projective bundle formula. Intersecting with $L$ gives
\begin{equation}\label{dghdghszdhsdzhs}
 \mathcal O_S(2D)\simeq\mathcal O_S(dL)\otimes f^*M,\qquad
 M\in\operatorname{Pic}(C),\quad \deg M=D\cdot L=0.
\end{equation}
Pushing forward \eqref{dghdghszdhsdzhs} and applying the projection formula gives a vector bundle
\begin{equation}\label{eq:binary-form-bundle}
 f_*\mathcal O_S(2D)\simeq M\otimes f_*\mathcal O_S(dL)
 \simeq M\otimes\operatorname{Sym}^{2d}(E^\vee)\otimes(\det E)^d .
\end{equation}
The canonical section of $\mathcal O_S(2D)$ thus gives a map
$M^\vee\to f_*\mathcal O_S(dL)$. Since $D$ contains no fiber, this map
is nowhere zero and identifies $M^\vee$ with a line subbundle.
Scalars act trivially on $\operatorname{Sym}^{2d}(E^\vee)\otimes(\det E)^d$,
so $f_*\mathcal O_S(dL)$ is the flat unitary bundle associated with the
action of $\rho$ on binary forms of degree $2d$.
Parallel transport in a flat unitary bundle preserves every holomorphic
subbundle of degree zero \cite[proof of Lemma~5.4]{Boden}. Hence the
line subbundle of binary forms defining $2D$ is parallel. Since the divisor of
roots depends only on the line of the form, the support of $D$ over the universal cover
$\widetilde C$ is $\widetilde C\times(D\cap F)$. Each orbit in $D\cap F$
gives a connected component over $C$. Since $D$ is irreducible, there
is just one orbit $O$, and $D=\Sigma_O$.

Conversely, let $O$ be a finite orbit of size $d$. Stability excludes
a fixed point, so $d\ge2$. A loop $\gamma$ based at $u$ permutes the points of $O$ by
$x\mapsto\rho(\gamma)x$. Let $C'\to C$ be the finite étale cover
corresponding to the kernel of this homomorphism
$\pi_1(C,u)\to\operatorname{Sym}(O)$, and put $S'=S\times_C C'$.
Over $C'$ the multisection splits into $d$ disjoint sections.
Choose a coordinate $z$ on $F$ in which two points of $O$ are $0$ and
$\infty$. Monodromy over $C'$ fixes both points, so it acts by scalings
and preserves the relative tangent vector field $z\,\partial/\partial z$ on
$S'$. Its zero divisor is equal to the sum of the two corresponding sections.
If $n=\deg(C'/C)$, each section maps onto $\Sigma_O$ with degree $n/d$.
Since $T_{S'/C'}$ is the pullback of $\mathcal O_S(L)$, pushing forward the sum of the two sections gives $(2n/d)\Sigma_O\sim nL$,
which proves \eqref{eq:orbit-multisection-class}. Since $L^2=0$,
we have $\Sigma_O\cdot L=0$.
\end{proof}

\begin{lemma}\label{lem:ordinary-monodromy-cases}
The divisor $L$ is semiample if and only if the projective monodromy
group is finite. If $H$ 
is infinite and proper in
$\operatorname{PU}(2)$, its unique finite orbit $O$ has two points and gives the unique bisection
$\Sigma_O$ of $L$-degree zero, and $|mL|=\{m\Sigma_O\}$ for every sufficiently divisible $m>0$.
If $H=\operatorname{PU}(2)$, then $L$ is strictly nef and no positive
multiple of $L$ is effective.
\end{lemma}

\begin{proof}
By stability, $H$ does not have a fixed point in $\mathbb P^1$. If $H$
is finite, it is dihedral, tetrahedral, octahedral, or icosahedral
by Klein's classification \cite[Part~I, Chapter~V, \S2]{Klein}.
The infinite proper closed subgroups of $\operatorname{SO}(3)$ are,
up to conjugacy, the circle of rotations about an axis and its normalizer
\cite[Theorem~XIII.6.1]{GSS}. The circle fixes both poles, so stability
excludes it. Its normalizer is the stabilizer of the unoriented axis.
Since
$\operatorname{im}\rho$ and $H$ have the same finite orbits,
Lemma~\ref{qwrfqwrfqwfqwf} identifies the irreducible curves of
$L$-degree zero with the finite $H$-orbits.
For finite $H$ there are infinitely many such orbits. For the stabilizer of
an axis, the two poles form the only finite orbit $O$, and for
$H=\operatorname{PU}(2)$ there are none.
By \eqref{eq:flat-curve-class}, a horizontal curve has square zero
exactly when it has $L$-degree zero. Nakayama proved that $L$ is
semiample if and only if there are at least three distinct irreducible
horizontal curves of square zero \cite[Theorem~8]{Nakayama}.
Thus $L$ is semiample exactly when $H$ is finite.
Since $L$ is nef of square zero, every member of $|mL|$ is supported
on curves of $L$-degree zero. In the axis case the unique bisection
$\Sigma_O$ satisfies $\Sigma_O\sim_{\mathbb Q}L$ by \eqref{eq:orbit-multisection-class}.
It is the only possible component. For $H=\operatorname{PU}(2)$ there are no such curves.
\end{proof}

\begin{proof}[Conclusion of the proof of Theorem~\ref{thm:ordinary}]
It remains to prove the assertion about $R(L,F)$.
If $H$ is finite, $L$ is semiample by Lemma~\ref{lem:ordinary-monodromy-cases}.
The fiber $F=f^*(u)$ is also semiample, since $\mathcal O_C(u)$ is
ample. Zariski's lemma gives
finite generation of $R(L,F)$ \cite[Lemma~2.8]{HK}.

Conversely, suppose $R(L,F)$ is finitely generated. Choose nonconstant
homogeneous generators $s_1,\ldots,s_r$, where $s_i$ is a section of
$\mathcal O_S(a_iL+b_iF)$, and take an integer $m>\max_i a_i$.
For $k>0$, the sections of $\mathcal O_S(kmL+kF)$ are spanned by
monomials in the $s_i$ for which the coefficients of $L$ add up to $km$
and those of $F$ to $k$. At most $k$ factors in such a monomial have
$b_i>0$, counted with multiplicity. Since each contributes less than $m$
to the coefficient of $L$, the monomial must contain some $s_i$ with
$b_i=0$. Since $mL+F$ is ample, $|k(mL+F)|$ is base point
free for large $k$. The sections $s_i$ with $b_i=0$ therefore have no
common zero. If $N$ is a common multiple of their coefficients $a_i$,
the sections $s_i^{N/a_i}$ generate $\mathcal O_S(NL)$. Thus $L$ is
semiample and $H$ is finite by Lemma~\ref{lem:ordinary-monodromy-cases}.
\end{proof}

\subsection{Proof of Theorem~\ref*{thm:trichotomy}}\label{sec:parabolic-proof}

Let $f\colon Y\to\mathbb P^1$ be the morphism induced by the projective bundle $p:\,\mathcal Y\to \mathcal P^1$.  
The maps to coarse moduli spaces fit into the
commutative square
\[
\begin{tikzcd}[row sep=1.4em,column sep=2.8em]
  \mathcal Y=\mathbb P_{\mathcal P^1}(\mathcal E) \arrow[r,"c"] \arrow[d,"p"'] &
  Y \arrow[d,"f"] \\
  \mathcal P^1 \arrow[r,"\pi"'] & \mathbb P^1
\end{tikzcd}
\]
Over $U=\mathbb P^1\setminus\{t_i\}$ we have $f^{-1}(U)=\mathbb P(E)|_U$. Write $B_i$ for the reduced fiber of $f$ over $t_i$.

\begin{lemma}\label{lem:parabolic-common-resolution}
To obtain $Y$ from $\mathbb P(E)$, blow up each marked point $P_i$
with weights $(p_i,q_i)$ in the fiber and base coordinates, respectively,
and contract the strict transforms of the fibers through these points.
\[
\begin{tikzcd}[row sep=1.1em,column sep={3.1em,between origins}]
 & W \arrow[dl,"\beta"'] \arrow[dr,"g"] & \\
 \mathbb P(E) & & Y\mathrlap{.}
\end{tikzcd}
\]
The exceptional divisor of $\beta$ over $P_i$ maps isomorphically onto
$B_i$, and $f^*(t_i)=q_iB_i\sim F$. The morphism $g$ sends the strict transform of
$\mathbb P(E_{t_i})$ to a cyclic quotient singularity of type
$\tfrac1{q_i}(1,p_i)$. The only other singular point on $B_i$ has type
$\tfrac1{q_i}(1,q_i-p_i)$.
\end{lemma}

\begin{proof}
Choose a base parameter $w$ at $t_i$ and a fiber coordinate $x$
vanishing at $P_i$. Over a disk around $t_i$, the surface $Y$ is
the quotient of $\Delta_t\times\mathbb P^1_z$ by the cyclic group action
\cite[(3.8)--(3.9)]{RSlocal}
\begin{equation}\label{eq:general-parabolic-action}
 (t,z)\longmapsto(\zeta t,\zeta^{-p_i}z),\qquad
 \zeta=\exp(2\pi\sqrt{-1}/q_i).
\end{equation}
On the punctured disk the identification with $\mathbb P(E)$ is given
by $w=t^{q_i}$ and $x=t^{p_i}z$ \cite[(3.11)]{RSlocal}.
Since $p_i$ and $q_i$ are coprime, the action is free except at
$(0,0)$ and $(0,\infty)$. Hence at a general point of $t=0$ the
quotient map is unramified and $z$ is a unit. The orders of $x,w$
along $B_i$ are therefore $p_i,q_i$, respectively. In particular,
the fiber defined by $w=0$ is $q_iB_i$.

The two local toric models have common torus coordinates $x,w$ and
the same rays for the zero and infinity sections. In the lattice
dual to $x,w$, the ray of a fiber is generated by the orders of
these two functions along it. For $\mathbb P(E_{t_i})$ this gives
$(0,1)$, and for $B_i$ it gives $(p_i,q_i)$. Adding $(p_i,q_i)$
to the fan of $\mathbb P(E)$ gives the weighted blow-up at $P_i$.
Removing the old ray $(0,1)$ then gives the fan of $Y$.
Thus $g$ contracts the strict transform of $\mathbb P(E_{t_i})$ and
identifies the exceptional divisor with $B_i$, since both correspond
to the ray $(p_i,q_i)$.

The function $z^{q_i}=x^{q_i}/w^{p_i}$ has a pole along the contracted
curve. Thus $g$ sends the curve to $z=\infty$ on $B_i$. There the action
on $(t,1/z)$ has weights
$(1,p_i)$. At $z=0$ the weights on $(t,z)$ are $(1,-p_i)$,
giving the other quotient singularity.
\end{proof}

\begin{figure}[htbp]
\centering
\begin{tikzpicture}[x=1cm,y=1cm,font=\small]
 \foreach \x/\t/\m/\k in {0/0/4/3,3.7/1/3/2,7.4/\infty/3/2}{
   \begin{scope}[shift={(\x,0)}]
     \path[fill=rulingblue!5,draw=rulingblue,line width=.7pt]
       (0,.86) circle (.64);
     \draw[rulingblue!50,line width=.4pt] (0,.86) ellipse (.27 and .64);
     \draw[rulingblue!50,line width=.4pt] (-.64,.86)
          arc[start angle=180,end angle=360,x radius=.64,y radius=.14];
     \draw[rulingblue!50,dashed,line width=.4pt] (.64,.86)
          arc[start angle=0,end angle=180,x radius=.64,y radius=.14];
     \fill[rulingblue] (0,1.50) circle (2.2pt);
     \node[anchor=west,text=rulingblue] at (.16,1.51) {$A_{\k}$};
     \fill[rulingrose] (0,.22) circle (2.2pt);
     \node[anchor=west,text=rulingrose] at (.16,.12) {$\tfrac1{\m}(1,1)$};
     \draw[black!35,densely dotted] (0,.16)--(0,-.49);
     \node[anchor=west,font=\scriptsize] at (.10,-.36) {$m=\m$};
     \fill (0,-.60) circle (1.35pt);
     \node[below] at (0,-.62) {$\t$};
   \end{scope}
 }
 \draw[black!75] (-.92,-.60)--(8.55,-.60) node[right] {$\mathbb P^1_\tau$};
 \draw[rulingrose,line width=.65pt] (3.7,.22) circle (4.4pt);
 \node[anchor=east,text=rulingrose] at (3.53,.11) {$h(R)$};
\end{tikzpicture}
\caption{The fibers of $f_Y$ over $0,1,\infty$.}
\label{fig:coarse-ruling}
\end{figure}
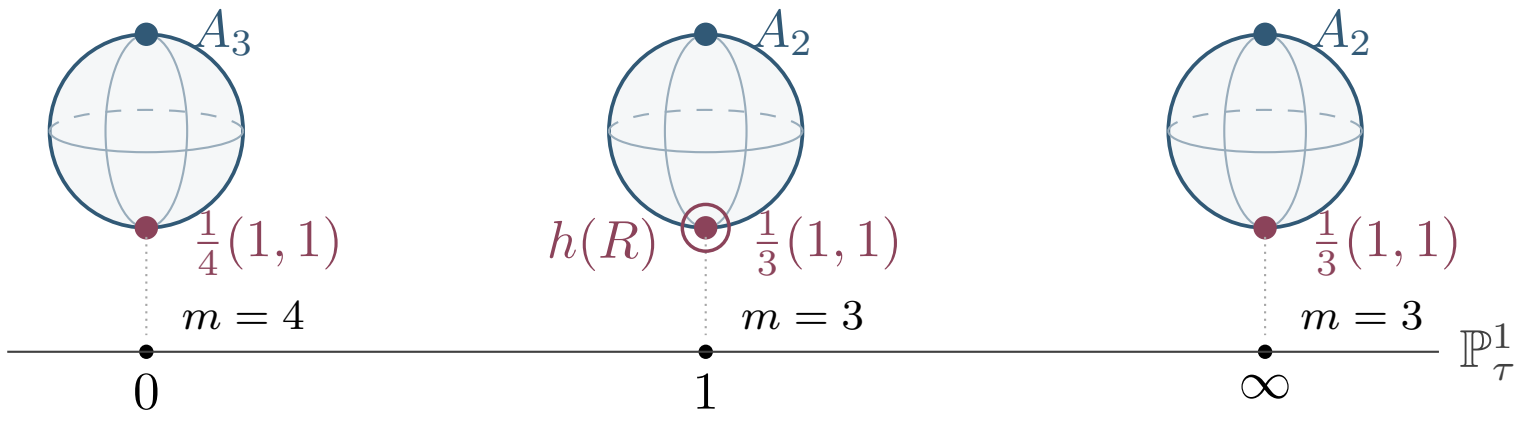

Figure~\ref{fig:coarse-ruling} shows both singularities on each of
the three fibers for weights $1/4,1/3,1/3$ that we will need later. For the minimal resolution
at an arbitrary weight, see \cite[\S\S1.2--1.3]{Rollin}.

The surface $Y$ is $\mathbb Q$-factorial since it has only cyclic
quotient singularities. The coarse moduli map $c$ is an isomorphism
away from these points, so $K_{\mathcal Y}\sim_{\mathbb Q}c^*K_Y$.
On the base, $w=t^{q_i}$ gives $K_{\mathcal P^1}\sim_{\mathbb Q}
\pi^*(K_{\mathbb P^1}+\sum_i(1-1/q_i)t_i)$
\cite[\S1.2 and Theorem~2.2]{GL}.
Pushing~forward
$-K_{\mathcal Y/\mathcal P^1}=p^*K_{\mathcal P^1}-K_{\mathcal Y}$
by $c$ gives
\begin{equation}\label{eq:orbifold-canonical-class}
 L\sim_{\mathbb Q}(\deg K_{\mathcal P^1})F-K_Y,\qquad
 \deg K_{\mathcal P^1}=-2+\sum_i(1-1/q_i).
\end{equation}

\begin{lemma}\label{lem:parabolic-cones}
The classes $F$ and $L$ form a basis of $\Cl(Y)_{\mathbb Q}$ and
generate both the nef and pseudoeffective cones of $Y$. They satisfy equations \eqref{werwerfgwergwergq}.
For every Weil divisor $D$ on $Y$,
\begin{equation}\label{eq:parabolic-curve-class}
 2[D]=(D\cdot L)F+(D\cdot F)L\qquad\text{in }\Cl(Y)_{\mathbb Q}.
\end{equation}
\end{lemma}

\begin{proof}
Distinct fibers of $f$ are disjoint and linearly equivalent, so $F^2=0$.
On the general fiber, $L$ has degree two since $T_F\simeq\mathcal O_{\mathbb P^1}(2)$.
To compute~$L^2$, write $\eta=c_1(\mathcal O_{\mathcal Y}(1))$.
Let $\mathcal Q=p^*\mathcal E/\mathcal O_{\mathcal Y}(-1)$ be the
tautological quotient line bundle. Since $c_1(\mathcal O_{\mathcal Y}(-1))=-\eta$,
we have $c_1(\mathcal Q)=p^*c_1(\mathcal E)+\eta$. It follows that
$-\eta\bigl(p^*c_1(\mathcal E)+\eta\bigr)=p^*c_2(\mathcal E)=0$.
Now $T_{\mathcal Y/\mathcal P^1}=\mathcal O_{\mathcal Y}(1)\otimes\mathcal Q$,
so $c^*L=2\eta+p^*c_1(\mathcal E)$. Since $c_1(\mathcal E)^2=0$,
$L^2=(c^*L)^2=4(\eta^2+\eta\,p^*c_1(\mathcal E))=0$.
This proves \eqref{werwerfgwergwergq}.

Let $D$ be a Weil divisor on $Y$. The divisor $2D-(D\cdot F)L$ has
degree zero on a general fiber because $L\cdot F=2$. Since every fiber
is irreducible, Sakai's lemma gives
$2D-(D\cdot F)L\sim_{\mathbb Q}f^*A$ for a rational divisor $A$
on $\mathbb P^1$ \cite[Lemma~2.7]{Sakai}. 
Intersecting with $L$ gives $2D\cdot L=2\deg A$, which proves
\eqref{eq:parabolic-curve-class}. In particular, $F$ and $L$ span
$\Cl(Y)_{\mathbb Q}$. 

For a semistable parabolic bundle of rank two, Bansal, Biswas and
Majumder show that the fiber and the normalized tautological class
generate both the nef and pseudoeffective cones
\cite[Corollary~3.10 and Theorem~3.14]{BBM}. They use projective bundles of quotients,
so we apply their result to the parabolic
dual of $E$. The fiber class is $F$, and the normalized tautological
class pulls back to
$\eta-\tfrac12p^*c_1(\mathcal E^\vee)=\tfrac12c^*L$.
Thus the two cones are generated by $F$ and $L$.
\end{proof}

\begin{lemma}\label{lem:parabolic-multisections}
Parallel transport gives a bijection between finite $\rho$-orbits
$O\subset F$ and irreducible curves of $L$-degree zero on $Y$.
The multisection $\Sigma_O$ corresponding to $O$ satisfies
$\Sigma_O\sim_{\mathbb Q}(|O|/2)L$.
\end{lemma}

\begin{proof}
Let $D$ be an irreducible curve with $D\cdot L=0$. Since $L$ has
positive degree on every reduced fiber, $D$ dominates $\mathbb P^1$.
By \eqref{eq:parabolic-curve-class}, $kD\sim mL$ for some positive
integers $k,m$ for which both divisors are Cartier.
The section defining $kD$ pulls back to a section of
$c^*\mathcal O_Y(mL)\simeq T_{\mathcal Y/\mathcal P^1}^{\otimes m}$.
Pushing forward by $p$ as in \eqref{eq:binary-form-bundle}, we obtain
a section of the vector bundle of binary forms
\[
 p_*T_{\mathcal Y/\mathcal P^1}^{\otimes m}
 \simeq\operatorname{Sym}^{2m}(\mathcal E^\vee)\otimes(\det\mathcal E)^m.
\]
The action of $\rho$ on binary forms of degree $2m$ gives this bundle
its flat unitary structure. Since $D$ contains no fiber, the section
spans a trivial line subbundle. As in the proof of Lemma~\ref{qwrfqwrfqwfqwf},
parallel transport preserves this line \cite[proof of Lemma~5.4]{Boden}
and hence its set of roots. 

Each orbit in $D\cap F$ gives a connected
component of $D\cap f^{-1}(U)$. Since $D$ is irreducible, there is
just one orbit $O$, and $D=\Sigma_O$.
Conversely, let $O\subset F$ be a finite monodromy orbit of size~$d$.
In a flat trivialization over a disk in $U$, parallel transport of $O$
gives $d$ disjoint constant sections. On overlaps the transition maps
permute these sections, so their union is an étale cover of $U$ of
degree~$d$. It is connected because $\pi_1(U,u)$ surjects onto
$\pi_1^{\rm orb}(\mathcal P^1,u)$ and the latter acts transitively on
$O$. Let $\Sigma_O$ be its closure in $Y$.
The permutation of $O$ induced by a loop $\gamma$ is
$x\mapsto\rho(\gamma)x$. Let $\mathcal C'\to\mathcal P^1$ be the
connected étale orbifold cover corresponding to the kernel of this
permutation action. Its degree $n$ is the order of the image in
$\operatorname{Sym}(O)$. Write
$r\colon\mathcal Y'=\mathcal Y\times_{\mathcal P^1}\mathcal C'\to\mathcal Y$
for the projection. Over $\mathcal C'$ monodromy fixes every $x\in O$,
so parallel transport of $x$ gives a section $S_x$ of
$\mathcal Y'\to\mathcal C'$. In a chart over a marked point the local
stabilizer fixes $x$, so the constant section descends there as well.
Distinct points of $O$ give disjoint sections.
Stability excludes a fixed point, so choose two distinct points $x,y\in O$.
As in the proof of Lemma~\ref{qwrfqwrfqwfqwf}, monodromy fixing both
points preserves a vector field on $F$ with simple zeros at $x$ and $y$.
It therefore defines a section of $T_{\mathcal Y'/\mathcal C'}\simeq
r^*T_{\mathcal Y/\mathcal P^1}$ with zero divisor $S_x+S_y$.

Under $c\circ r$, each $S_x$ maps onto $\Sigma_O$. Over $U$, the
section has degree $n$ over the base, while $\Sigma_O$ has degree $d$.
Thus $S_x\to\Sigma_O$ has degree $n/d$. It follows that
$S_x+S_y$ pushes forward to $(2n/d)\Sigma_O$.
By the projection formula the class of the same divisor pushes forward to
\[
 c_*r_*r^*c_1(T_{\mathcal Y/\mathcal P^1})
 =n\,c_*c_1(T_{\mathcal Y/\mathcal P^1})=nL.
\]
Hence $\Sigma_O\sim_{\mathbb Q}(d/2)L$, and $L^2=0$ gives
$\Sigma_O\cdot L=0$.
\end{proof}

\begin{lemma}\label{lem:parabolic-semiampleness}
The divisor $L$ is semiample if and only if $H$ is finite.
If $H$ is infinite and proper in $\operatorname{PU}(2)$, the unique
irreducible curve of $L$-degree zero is a bisection. If
$H=\operatorname{PU}(2)$, then $L$ is strictly nef and no positive
multiple of $L$ is effective.
\end{lemma}

\begin{proof}
Stability excludes a common fixed point of $H$ in $F$, so the
classification in the proof of Lemma~\ref{lem:ordinary-monodromy-cases}
gives the same three possibilities for $H$. 

If $H$ is finite, the
quotient map $F\to F/H\simeq\mathbb P^1$ is invariant under monodromy.
It extends by parallel transport to $\mathcal Y$ and descends to a
morphism $g\colon Y\to F/H$. A general fiber of $g$ is the multisection
of an orbit of size $|H|$. By Lemma~\ref{lem:parabolic-multisections},
its class is $(|H|/2)L$ in $\Cl(Y)_{\mathbb Q}$.
The fibers of $g$ form a base-point-free pencil, so $L$ is semiample.

Since $L$ is nef and $L^2=0$, every component of a divisor in $|mL|$
has $L$-degree zero.
For $H\simeq\operatorname{O}(2)$ the two poles of the rotation axis
form the unique finite orbit $O$. Thus every member of $|mL|$ for $m>0$ is supported on the bisection
$\Sigma_O$, and $L$ is not semiample.
For $H=\operatorname{PU}(2)$ there are no finite orbits. In this case
$L$ is strictly nef and no positive multiple of $L$ is effective.
\end{proof}

\begin{proof}[Conclusion of the proof of Theorem~\ref{thm:trichotomy}]
Let $\widetilde Y\to Y$ be a smooth projective resolution. The rational
surface $\widetilde Y$ has finitely generated Picard group, and
pushforward maps $\operatorname{Pic}(\widetilde Y)$ onto $\Cl(Y)$.
Since $Y$ is projective and $\mathbb Q$-factorial, the criterion of
Artebani, Hausen and Laface
\cite[Corollary~2.6]{AHL} says that the Cox ring is finitely generated
if and only if the effective cone is rational polyhedral and every nef
rational class is semiample. In particular, finite generation implies
that $L$ is semiample. Conversely, if $L$ is semiample, both $L$ and
$F=f^*(u)$ have base-point-free multiples. By Lemma~\ref{lem:parabolic-cones},
they generate the nef and pseudoeffective cones. They therefore
generate the effective cone as well, and every nef rational class is
semiample. Thus $\Cox(Y)$ is finitely generated if and only if $L$
is semiample, which by Lemma~\ref{lem:parabolic-semiampleness} is
equivalent to finiteness of $H$.
\end{proof}

\section{Parabolic structures at three points of \texorpdfstring{$\mathbb P^1$}{the projective line}}\label{sec:three-flags}

Let $E=\mathbb C^2\otimes\mathcal O_{\mathbb P^1}$.
Choose distinct points $t_1,t_2,t_3\in \mathbb P^1$ and distinct lines
$\ell_1,\ell_2,\ell_3\subset\mathbb C^2$. At $t_i$ the line $\ell_i$
has weight $\alpha_i\in\mathbb Q\cap(0,1)$ and the quotient line has
weight zero. 
We choose coordinates on the two factors of
$\mathbb P(E)=\mathbb P^1_\theta\times\mathbb P^1_\tau$ so that
the points $P_i=([\ell_i],t_i)$ of $\mathbb P(E)$ are 
\begin{equation}\label{eq:three-ruled-points}
 P_1=(\infty,0),\qquad P_2=(0,\infty),\qquad P_3=(1,1).
\end{equation}

\begin{figure}[htbp]
\centering
\input{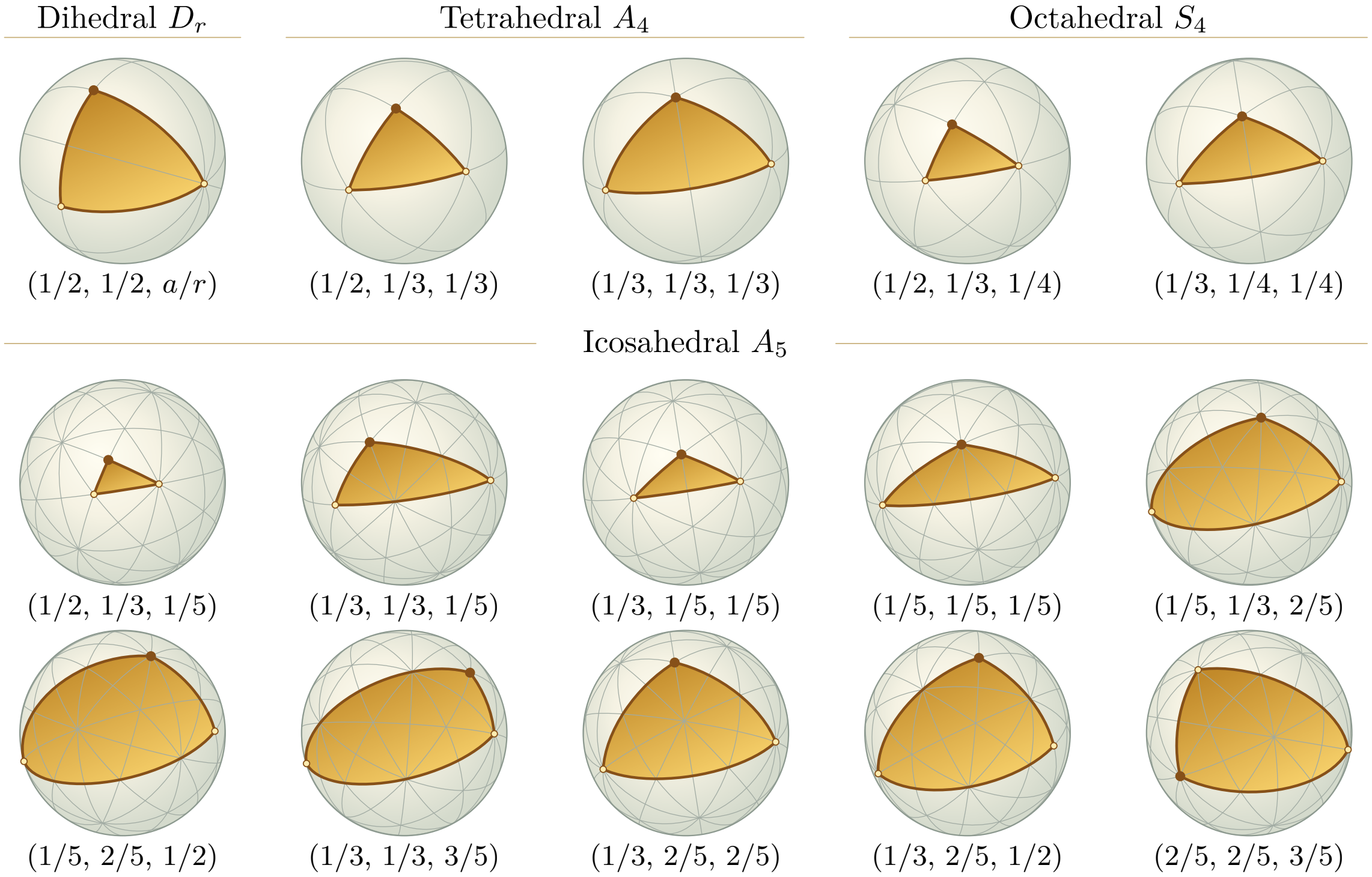}
\par\smallskip
\caption[Spherical triangles with finite projective monodromy]{Spherical triangles with finite projective monodromy. The labels give the parabolic weights for cases I--XV of Schwarz's table \cite[\S\,VI]{Schwarz}.}
\label{fig:schwarz}
\end{figure}

\begin{lemma}\label{lem:parabolic-monodromy}
Put $s=\alpha_1+\alpha_2+\alpha_3$. The parabolic bundle is stable if
and only if
\begin{equation}\label{eq:triangle-stability}
 2\max_i\alpha_i<s<2.
\end{equation}
A stable bundle has finite projective monodromy precisely for the weight triples listed in 
Figure~\ref{fig:schwarz}, up to permutation
and simultaneous replacement of two weights $\alpha_i$, $\alpha_j$ by
$1-\alpha_i$, $1-\alpha_j$. The~headings give the corresponding projective monodromy
groups. For every other stable rational triple, the projective monodromy is
dense in $\operatorname{PU}(2)$.
\end{lemma}

\begin{proof}
The parabolic slope of $E$ is $s/2$. A constant line subbundle meets
at most one of the three flags, so its largest possible parabolic degree
is $\max_i\alpha_i$. Every other line subbundle has degree at most $-1$,
hence parabolic degree at most $s-1$. The unique isomorphism
$\mathbb P^1\to\mathbb P(\mathbb C^2)$ taking $t_i$ to $[\ell_i]$
pulls back the tautological line bundle to a line subbundle of $E$ of
degree $-1$ through all three flags. Thus $s-1$ is attained.
Comparing both degrees with $s/2$ gives \eqref{eq:triangle-stability}.

Assume now that the bundle is stable. Choose generators $\gamma_i$ of
$\pi_1(U,u)$ given by positive loops around the three marked points, with
$\gamma_1\gamma_2\gamma_3=1$, and put
$A_i=\rho(\gamma_i)$. To lift the $A_i$ to $\operatorname{SU}(2)$, double
the stabilizer orders of $\mathcal P^1$. On this orbifold let $T_i$ be the
reduced divisor over $t_i$ and put $M=\mathcal O(\sum_i p_iT_i)$.
Choose a local frame $e_0,e_1$ of the pullback of $\mathcal E$ with weights
$0,2p_i$. If $z^{2q_i}$ is a base parameter, then $e_0,z^{2p_i}e_1$
give a frame of $E$. Thus a nonzero constant section of $\det E$ has
divisor $\sum_i2p_iT_i$ in the pull-back determinant, which is therefore
isomorphic to $M^{\otimes2}$.

The unitary connection on $\mathcal E$ has scalar curvature
\cite[Theorem~5.1]{Boden}. Give $M$ the connection inducing the determinant connection on $M^{\otimes2}$. Tensoring the pulled-back bundle by $M^\vee$
then cancels the scalar curvature and trivializes the determinant connection.
The resulting flat connection has the same projective monodromy on $U$.
The stabilizer acts on the twisted fiber with weights $-p_i,p_i$ modulo
$2q_i$. Thus the local monodromies give lifts of
$A_i$ to $\operatorname{SU}(2)$ with eigenvalues $e^{\pm\pi\sqrt{-1}\,\alpha_i}$
and product equal to the identity.

The lifts orient the rotation axes. By Hurtubise and Jeffrey
\cite[p.~1250]{HJ}, their positive endpoints on the unit sphere form a
spherical triangle with angles $\pi(1-\alpha_i)$. At each vertex the product of
the two adjacent side reflections is $A_i$ or its inverse. Thus the
projective monodromy group is the subgroup of even products of the three
side reflections. Crossing the side opposite the first vertex replaces
the other two angles by their supplementary angles. The resulting triangle has
angles $\pi(1-\alpha_1),\pi\alpha_2,\pi\alpha_3$. For each case in
Figure~\ref{fig:schwarz}, these angles occur in counterclockwise order
from the solid dot. Crossing any side replaces two weights by their complements
and preserves the reflection group.

We use a classification, due to Schwarz, of the spherical triangles whose side reflections
generate a finite group \cite[\S\,VI, p.~323]{Schwarz}. Figure~\ref{fig:schwarz} gives the fifteen cases of his
table in parabolic weights, up to the choice of triangle and the
ordering of its vertices.
In the dihedral family, the two half-turns generate the group $D_r$
of order $2r$, where $a/r$ is in lowest terms.

It remains to show that an infinite projective monodromy group is
dense.
Otherwise, by Theorem~\ref{thm:trichotomy},
it must preserve an unordered pair of opposite points.
Stability excludes a common fixed point,
so at least one rotation exchanges the points. Since $A_1A_2A_3=1$,
exactly two do. After cyclically ordering the loops we may take them
to be $A_1$ and $A_2$. Both are half-turns, and their product
$A_3^{-1}$ has finite order because $\alpha_3$ is rational. They
therefore generate a finite dihedral group, a contradiction.
\end{proof}

\begin{corollary}\label{cor:ordered-monodromy}
The weights $1/4,1/3,1/3$ define a stable bundle with dense projective monodromy.
\end{corollary}

\begin{proof}
Here $s=11/12$ and $2\max_i\alpha_i=2/3$, so the bundle is stable,
but the weights do not appear in Figure~\ref{fig:schwarz}.
One can also argue directly.
The local monodromies have orders $4,3,3$ and product one. If they
preserved an unoriented axis, they would fix both poles, since every
rotation exchanging the poles has order two. Stability excludes this.
By the classification in Lemma~\ref{lem:ordinary-monodromy-cases},
the only remaining possibilities are finite groups  $A_4,S_4,A_5$. Only $S_4$
has elements of order four, but a $4$-cycle and two $3$-cycles have odd
product, which therefore can not be equal to identity. 
Thus the projective monodromy is dense in $\operatorname{PU}(2)$.
\end{proof}

\FloatBarrier

\section{The contraction from \texorpdfstring{$X$ to $Y$}{X to Y}}\label{sec:ruling}

We now take the weights $1/4,1/3,1/3$ of
Corollary~\ref{cor:ordered-monodromy}. The first two marked points
in \eqref{eq:three-ruled-points}, $P_1=(\infty,0)$ and $P_2=(0,\infty)$,
are fixed by the standard dense algebraic
torus of $\mathbb P(E)=\mathbb P^1_\theta\times\mathbb P^1_\tau$.
The construction of $Y$
from Lemma~\ref{lem:parabolic-common-resolution} starts with 
the weighted blow-ups at $P_1$ and $P_2$, with weights $(1,4)$ in local parameters
$(1/\theta,\tau)$ and weights $(1,3)$ in local parameters $(\theta,1/\tau)$, respectively,
followed by the contraction of the strict transforms of the two fibers.

The resulting toric surface $X_q$ is the weighted blow-up  of
$\mathbb P(1,3,4)$ at $q=[1:0:0]$ with weights $(3,4)$, as in
Definition~\ref{wetgwtgwtegwetghwetg}. On the chart $U\ne0$ put
$v=V/U^3$ and $w=W/U^4$. The pencil $[V^4:W^3]$ has $q$ as its unique base point.
The monomials
\begin{equation}\label{eq:ruling-coordinates}
 \theta=w/v,\qquad \tau=v^4/w^3,\qquad
 v=\theta^3\tau,\qquad w=\theta^4\tau
\end{equation}
identify the dense algebraic  tori of $\mathbb P(E)$ and $X_q$. In these
coordinates, the pencil $[V^4:W^3]$ defines the projection given by $\tau$.

\begin{figure}[hbtp]
\centering
\begin{tikzpicture}[font=\footnotesize,
  boundary/.style={draw=black!65,line width=.7pt},
  oldfiber/.style={draw=rulingrose,line width=.8pt},
  fanlabel/.style={inner sep=1.1pt,fill=white}]
 \foreach \panel/\offset in {1/0,2/5.05,3/10.10}{
  \begin{scope}[shift={(\offset,0)}]
   \begin{scope}[x=.52cm,y=.52cm]
    \foreach \a in {-4,...,3}
     \foreach \b in {-2,...,2}
      \fill[black!24] (\a,\b) circle[radius=.5pt];
    \ifnum\panel=1\relax
     \draw[boundary,-{Stealth[length=3.5pt,width=3.5pt]}] (0,-2.25)--(0,2.25);
     \node[fanlabel,left,font=\scriptsize] at (0,2.22) {$b$};
    \else
     \draw[boundary] (0,-2.25)--(0,2.25);
    \fi
    \foreach \b in {-1,1}
     \fill[black!65] (0,\b) circle[radius=1.5pt];
    \ifnum\panel=1\relax
     \draw[boundary,-{Stealth[length=3.5pt,width=3.5pt]}] (-4.45,0)--(3.50,0);
     \node[fanlabel,right,font=\scriptsize] at (3.50,0) {$a$};
     \foreach \a in {-1,1}
      \fill[black!65] (\a,0) circle[radius=1.5pt];
     \node[fanlabel,above] at (-3.05,0) {$\tau=0$};
     \node[fanlabel,below] at (2.55,0) {$\tau=\infty$};
     \node[fanlabel,right] at (0,1.78) {$\theta=0$};
     \node[fanlabel,right] at (0,-1.82) {$\theta=\infty$};
     \node at (-1.95,-1.01) {$P_1$};
     \node at (1.85,1.02) {$P_2$};
    \fi
    \ifnum\panel=2\relax
     \draw[oldfiber] (-4.45,0)--(3.50,0);
     \foreach \a in {-1,1}
      \fill[rulingrose] (\a,0) circle[radius=2pt];
     \node[fanlabel,text=rulingblue] at (-1.75,-1.55) {$A_3$};
     \node[fanlabel,text=rulingblue] at (1.55,1.45) {$A_2$};
     \node[fanlabel,above=1.8pt,text=rulingrose] at (-1.30,0) {$\tau=0$};
     \node[fanlabel,below=1.8pt,text=rulingrose] at (1.30,0) {$\tau=\infty$};
    \fi
    \ifnum\panel>1\relax
     \foreach \a/\b in {-4/-1,3/1}{
      \draw[boundary] (0,0)--({1.09*\a},{1.09*\b});
      \node[draw=black!75,fill=white,inner sep=0pt,minimum size=4.1pt]
        at (\a,\b) {};
     }
    \fi
    \ifnum\panel=3\relax
     \node[fanlabel,below] at (-3.20,-1.18) {$(-4,-1)\; V=0$};
     \node[fanlabel,above] at (2.50,1.18) {$W=0\; (3,1)$};
     \node[fanlabel,left] at (0,1.88) {$E_q$};
     \node[fanlabel,right] at (0,-1.88) {$U=0$};
    \fi
    \fill (0,0) circle[radius=1.25pt];
   \end{scope}
   \ifcase\panel\or
    \node at (0,1.57) {$\mathbb P^1_\theta\times\mathbb P^1_\tau$};
   \or
    \node at (0,1.57) {Common refinement};
   \or
    \node at (0,1.57) {$X_q$};
   \fi
  \end{scope}
 }
\end{tikzpicture}
\caption{Two fans and their common refinement.}
\label{fig:marked-fan}
\end{figure}
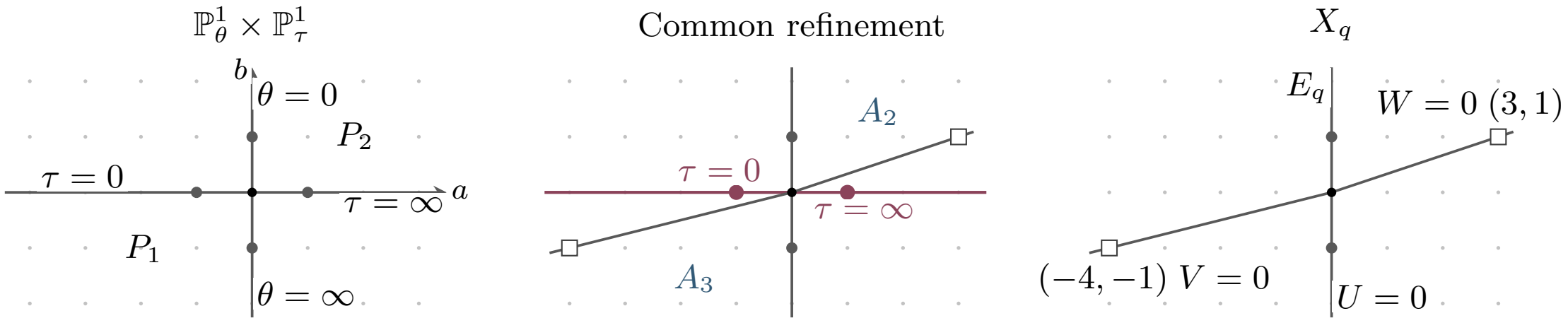

To draw the fans, we use the basis 
of the lattice of one-parameter subgroups 
dual to the basis of characters $\tau^{-1},\theta$. A torus-invariant
prime divisor $D$ gives the primitive ray generator
$(a,b)=(\operatorname{ord}_D(\tau^{-1}),\operatorname{ord}_D\theta)$
\cite[Propositions~4.1.1--4.1.2]{CLS}. In Figure~\ref{fig:marked-fan}
the two blow-ups add rays spanned by $(-4,-1)$ and $(3,1)$ to the four coordinate rays
of $\mathbb P^1_\theta\times\mathbb P^1_\tau$. Contracting the strict transforms of the two fibers removes the rays spanned by $(-1,0)$ and $(1,0)$.
On $\mathbb P(1,3,4)$ the identities
$\theta=W/(UV)$ and $\tau=V^4/W^3$ show that the rays of $U=0$, $V=0$
and $W=0$ as generated by $(0,-1)$, $(-4,-1)$ and $(3,1)$, respectively. The fourth ray, generated by 
$(0,1)=3(-4,-1)+4(3,1)$, gives the divisor $E_q$ of the weighted
blow-up at $q$. 

With $\tau^{-1}$ as the torus coordinate on the base, the projection
$(a,b)\mapsto a$ induces the morphism $X_q\to\mathbb P^1_\tau$
\cite[Theorem~3.3.4(a)]{CLS}. Write $f_X$ for its composition with
$X\to X_q$. The only ray over the ray that corresponds to $0\in \mathbb P^1_\tau$ is generated by $(-4,-1)$, so the strict
transform of $V=0$ occurs in that fiber with multiplicity four.
It has class $3H-3E_q$ since $V$ has weighted degree three, $v$
vanishes to order three along $E_q$, and $p=[1:1:1]$ lies over $1$.
Thus
\begin{equation}\label{eq:toric-fibers}
 [f_X^*(0)]=4(3H-3E_q)=12H-12E_q .
\end{equation}

It remains to modify the fiber over $1\in \mathbb P^1_\tau$, the closure of the torus curve
$v^4=w^3$ in $X_q$. By~\eqref{eq:ruling-coordinates}, its marked point
$P_3=(1,1)$ is $p=[1:1:1]$. Lemma~\ref{lem:parabolic-common-resolution}
gives the weighted blow-up at $p$ with weights $(1,3)$ in
$(\theta-1,\tau-1)$, followed by the contraction of the strict
transform $R$ of this fiber.
Near $p$, the function $w^3-v^4=-w^3(\tau-1)$ defines the fiber
over $1$. On this fiber $v-1=\theta^3-1$ has a simple zero at $p$.
The divisor $3p$ on the fiber therefore has ideal
\begin{equation}\label{eq:third-marking}
 \bigl((v-1)^3,w^3-v^4\bigr)=\bigl((\theta-1)^3,\tau-1\bigr)
 \qquad\text{in }\quad \mathcal O_{X_q,p}.
\end{equation}
Thus the weighted blow-up is $X$ of Definition~\ref{wetgwtgwtegwetghwetg},
and the morphism $h\colon X\to Y$ contracts precisely $R$.
Writing $f_Y$ for the induced morphism of
coarse spaces, we have a commutative diagram
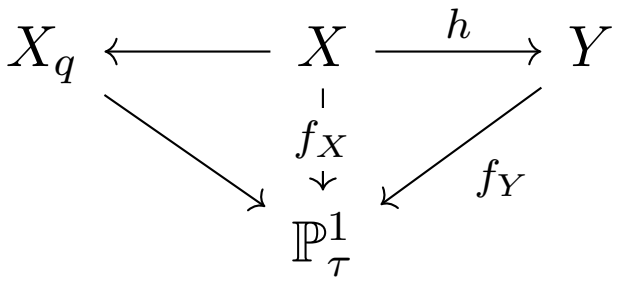
\[
\begin{tikzcd}[row sep=1.5em,column sep=2.8em]
 X_q \arrow[dr] & X \arrow[l] \arrow[r,"h"] \arrow[d,"f_X" description] &
 Y \arrow[dl,"f_Y"] \\
 & \mathbb P^1_\tau &
\end{tikzcd}
\]

\begin{lemma}\label{lem:marked-resolution}
On $X$ we have
\[
 f_X^*(1)=R+3E_p,\qquad R\cdot E_p=1,\qquad [R]=12H-3E_p-12E_q .
\]
\end{lemma}

\begin{proof}
Set $s=\theta-1$ and $t=\tau-1$. The strict transform $R$ of $t=0$
meets $E_p$ in the chart with coordinates $s,u=t/s^3$. Here $R$ has
equation $u=0$ and $E_p$ has equation $s=0$, so they meet transversely
at one point. The equality $t=s^3u$ gives $f_X^*(1)=R+3E_p$.
Since the fibers over $0$ and $1$ are linearly equivalent,
 \eqref{eq:toric-fibers} gives the class of $R$.
\end{proof}

\begin{lemma}\label{lem:intersections}
The classes $H,E_p,E_q$ are pairwise orthogonal for the intersection
pairing, and 
$$H^2=1/12,\quad E_p^2=-1/3,\quad E_q^2=-1/12.$$
\end{lemma}

\begin{proof}
Let $H_0$ be the divisor $U=0$ on $\mathbb P(1,3,4)$. The coordinate
curves $V=0$ and $W=0$ have classes $3H_0$ and $4H_0$. They meet only
at $q$, where their local equations $v,w$ are coordinates on the
smooth chart $U\ne0$. Thus $12H_0^2=1$. Both blow-ups are isomorphisms
near $H_0$, so $H^2=H_0^2=1/12$ and $H$ is disjoint from $E_p$ and
$E_q$. The divisors $E_p$ and $E_q$ are disjoint.

Let $F$ be a general fiber of $f_X$. Distinct fibers are disjoint
and linearly equivalent, so $F^2=0$. By \eqref{eq:toric-fibers},
$F\sim 12(H-E_q)$. Since $H\cdot E_q=0$, we obtain
$0=F^2=144(H^2+E_q^2)$, hence $E_q^2=-1/12$.
Finally, $F$ is disjoint from $E_p$. By Lemma~\ref{lem:marked-resolution},
$F\sim R+3E_p$ and $R\cdot E_p=1$. Thus
$0=F\cdot E_p=1+3E_p^2$, giving $E_p^2=-1/3$.
\end{proof}

\begin{lemma}\label{lem:strictly-nef-orbifold}
The class $L$ on $Y$ is strictly nef, with $L^2=0$
and $L\cdot F=2$. On $X$ we have
\[
 h^*L\sim_{\mathbb Q}5H-2E_p-3E_q=D .
\]
The only irreducible curve of $D$-degree zero is $R$.
\end{lemma}

\begin{proof}
By Corollary~\ref{cor:ordered-monodromy}, the projective monodromy is
dense for weights $1/4,1/3,1/3$. Thus $L$ is strictly nef, $L^2=0$
and $L\cdot F=2$ by Theorem~\ref{thm:trichotomy}.

Write $h^*L=aH+bE_p+cE_q$ in $\Cl(X)_{\mathbb Q}$.
A general fiber of $f_X$ maps isomorphically onto a fiber of $f_Y$,
whereas $h$ contracts $R$. Therefore $h^*L$ has intersection two
with the fiber class $12H-12E_q$ and zero with
$R\sim 12H-3E_p-12E_q$. By Lemma~\ref{lem:intersections}, these
two intersections give $a+c=2$ and $a+b+c=0$, so $b=-2$.
Since $(h^*L)^2=L^2=0$, the same intersection numbers give
$a^2-4b^2-c^2=0$. Thus $(a-c)(a+c)=16$, so $a-c=8$.
We obtain $a=5$, $c=-3$ and $h^*L\sim_{\mathbb Q}D$.
If $C\subset X$ is an irreducible curve other than $R$, then $h(C)$
is a curve and $D\cdot C=L\cdot h_*C>0$ by strict nefness.
The same formula gives $D\cdot R=0$.
\end{proof}

\begin{proof}[Proof of Theorem~\ref{thm:main}]
Proposition~\ref{prop:cox-identification} identifies $\mathcal A$ with $\Cox(X)$ as graded rings.
By Lemma~\ref{lem:strictly-nef-orbifold}, $D$ is nef of square zero
and $R$ is the only irreducible curve of $D$-degree zero.
If $B\in|mD|$ for some $m>0$, then $D\cdot B=mD^2=0$, so $B$ is
supported on $R$. But $R$ lies in the fiber over $1$, whereas $B$
meets a general fiber in degree $m(L\cdot F)=2m$.
\end{proof}

\section{The invariant rings as Cox rings}\label{sec:cox}

We regard $X$ as the weighted blow-up of $X_q$ and $\tilde X$ as
the weighted blow-up of $\mathbb P(3,4,5)$. In each case we blow up the
identity $(1,1)$ of the dense torus. The Cox rings of
$X_q$ and $\mathbb P(3,4,5)$ are polynomial rings since these surfaces
are toric \cite[Proposition~1.1]{Cox}.
We~follow the argument of Castravet and Tevelev
\cite[proof of Theorem~1.1]{CT}. On the open set $x_0\ne0$, we identify
the toric homogeneous coordinates with polynomial $\Ga^2$-invariants.

Let $Z$ be a normal projective surface with free class group. Choose
Weil divisors $D_1,\ldots,D_r$ representing a basis of $\Cl(Z)$.
Recall that
\begin{equation}\label{eq:cox-definition}
 \Cox(Z)=\bigoplus_{(n_1,\ldots,n_r)\in\mathbb Z^r}
 H^0\!\left(Z,\mathcal O_Z\!\left(\textstyle\sum_i n_iD_i\right)\right).
\end{equation}
A nonzero section of degree $D=\sum_i n_iD_i$ is represented by a rational
function $f$ such that $\operatorname{div}_Z(f)+D\ge0$. Sections multiply
as rational functions.

Let $\pi\colon\widehat Z\to Z$ be the weighted blow-up at a smooth
point $p$ with coprime positive weights $(a,b)$ in local parameters
$\xi,\eta$, and let $E$ be the exceptional divisor. Choose the divisors $D_i$
with supports disjoint from $p$, and use the same notation for their
strict transforms. A~section $F\in \Cox(Z)$ of degree $D$ is then represented
near $p$ by a regular function~$f$. Write
$$\nu_p(F)=\operatorname{ord}_E(\pi^*f).$$
For $F\ne0$, this is the least value of $aj+bk$
for which $\xi^j\eta^k$ has nonzero coefficient in the expansion of $f$ \cite[Definition~32]{K}. We set $\nu_p(0)=+\infty$.

\begin{lemma}\label{lem:weighted-linear-system}
The classes of $D_1,\ldots,D_r,E$ form a basis of $\Cl(\widehat Z)$.
Let $T$ be the canonical section of $E$. For each $m\in\mathbb Z$, the
homogeneous piece of degree $D-mE$ is the subspace of $\Cox(Z)[T^{\pm1}]$
given by
\begin{equation}\label{eq:weighted-linear-system}
 \Cox(\widehat Z)_{D-mE}
 =\{F T^{-m}: F\in\Cox(Z)_D,\ \nu_p(F)\ge m\}.
\end{equation}
\end{lemma}

\begin{proof}
The pushforward $\pi_*\colon\Cl(\widehat Z)\to\Cl(Z)$ is surjective,
with kernel generated by $[E]$.
If a multiple of $E$ is principal, the defining function has zero
divisor on $Z$ and hence is constant. This proves the basis assertion.
Since $\widehat Z\setminus E\simeq Z\setminus\{p\}$, a section of
$D-mE$ determines a section of $D$ away from $p$. By normality it
extends to a section $F$ on $Z$. Conversely, $F$ gives a section of
$D-mE$ precisely when $\nu_p(F)\ge m$. Sending this section to $F T^{-m}$
respects multiplication and gives \eqref{eq:weighted-linear-system}.
\end{proof}

\subsection{The action of $\Ga^2$ on seven variables}\label{sec:seven-cox}
The four rays of the fan of $X_q$ in Figure~\ref{fig:marked-fan}
give the strict transforms of $U=0$, $V=0$, $W=0$ and the divisor
$E_q$. By Lemma~\ref{lem:weighted-linear-system}, $H,E_q$ form a basis
of $\Cl(X_q)$. Write $U,V_q,W_q,T_q$ for the four canonical sections. Then
\[
 \Cox(X_q)=\mathbb C[U,V_q,W_q,T_q],\qquad
 (\deg U,\deg V_q,\deg W_q,\deg T_q)
 =(H,3H-3E_q,4H-4E_q,E_q).
\]
The divisor $U=0$ misses $q$. The total transforms of $V=0$ and $W=0$
contain $E_q$ with multiplicities $3$ and $4$, the weights of the
blow-up at $q$. Thus on the common dense torus of $\mathbb P(1,3,4)$
and $X_q$, we can write $v,w$ in the Cox coordinates of $X_q$ as
\begin{equation}\label{eq:cox-torus}
 v=\frac{V}{U^3}=\frac{T_q^3V_q}{U^3},\qquad
 w=\frac{W}{U^4}=\frac{T_q^4W_q}{U^4}.
\end{equation}

On $\mathbb C[x_0,\ldots,x_4,y_0,y_1]$, the two derivations defining
the action in \eqref{eq:jordan-pairs} are given by
\[
 D x_j=x_{j-1},\qquad E x_j=x_{j-2},\qquad D y_1=y_0,
 \qquad D y_0=E y_0=E y_1=0,
\]
where $x_i=0$ for $i<0$. We use the $\mathbb Z^3$-grading in which
$\deg x_j=(1,0,j)$ and $\deg y_j=(0,1,j)$. For a monomial of multidegree
$(\alpha,\gamma,d)$, the first two entries are its degrees in the
$x$-variables and the $y$-variables. The third is the sum of the
subscripts of its factors, counted with multiplicity. The derivations
$D,E$ have degrees $(0,0,-1),(0,0,-2)$, respectively. Their common
kernel $\mathcal A$ inherits the grading.

On the open set $x_0\ne0$ every orbit meets the linear subspace
$x_1=x_2=0$ in exactly one point. Indeed, $(\lambda,\mu)\in\Ga^2$ sends
$x_1,x_2$ to
\[
 x_1+\lambda x_0,\qquad
 x_2+\lambda x_1+(\mu+\lambda^2/2)x_0 .
\]
Both vanish for $\lambda=-x_1/x_0$ and $\mu=x_1^2/(2x_0^2)-x_2/x_0$.
These parameters are regular on the open set $x_0\ne0$ in $\mathbb A^7$,
so this open set is the product of $\Ga^2$ with the slice
$x_0\ne0$, $x_1=x_2=0$.

Let $x'_j$ be the pullback of the coordinate $x_j$ under the projection
onto the slice. Thus $x'_j$ is a regular function on $\{x_0\ne0\}\subset\mathbb A^7$.
It is $\Ga^2$-invariant because every point of an orbit projects to
the same point of the slice. Put
$B_3=3x_0^2x'_3$ and $B_4=-4x_0^3x'_4$. Substitution gives the polynomial
invariants
\begin{align*}
 B_3&=x_1^3-3x_0x_1x_2+3x_0^2x_3,\\
 B_4&=x_1^4-4x_0x_1^2x_2+x_0^2(4x_1x_3+2x_2^2)-4x_0^3x_4 .
\end{align*}
Put $J_1=y_0x_1-x_0y_1$. Define a homomorphism
$\Phi\colon\Cox(X_q)\to\mathcal A$ by
\begin{equation}\label{eq:seven-polynomial-coordinates}
 (U,V_q,W_q,T_q)\longmapsto(J_1,B_3,B_4,y_0).
\end{equation}

\begin{lemma}\label{lem:localized-kernel}
The map \eqref{eq:seven-polynomial-coordinates} extends to an isomorphism
$\Cox(X_q)[x_0^{\pm1}]\simeq\mathcal A[x_0^{-1}]$.
\end{lemma}

\begin{proof}
Every regular function on $x_0\ne0$ has the form $f/x_0^m$ for a
polynomial $f$ and some $m\ge0$. Since $x_0$ is invariant, the fraction
is invariant if and only if $f$ is invariant on this open set, hence
on $\mathbb A^7$ by density. Thus $\mathcal A[x_0^{-1}]$ is the ring
of invariant regular functions on $x_0\ne0$.

Restriction to the slice $x_1=x_2=0$, $x_0\ne0$, identifies this ring
with the coordinate ring of the slice. Indeed, every orbit meets the
slice, so an invariant function is determined by its restriction.
Conversely, pullback by the projection onto the slice extends every
regular function on the slice to an invariant regular function on $x_0\ne0$.

The coordinate ring of the slice is the polynomial ring in
$y_1,x_3,x_4,y_0$ over $\mathbb C[x_0^{\pm1}]$. On the slice the
images of the four Cox coordinates in \eqref{eq:seven-polynomial-coordinates}
are given by
\[
 (J_1,B_3,B_4,y_0)=(-x_0y_1,\,3x_0^2x_3,\,-4x_0^3x_4,\,y_0).
\]
Each of the four coordinates $y_1,x_3,x_4,y_0$ has been multiplied
by a unit in $\mathbb C[x_0^{\pm1}]$. The four restrictions therefore
freely generate the coordinate ring over $\mathbb C[x_0^{\pm1}]$.
Since $\Cox(X_q)=\mathbb C[U,V_q,W_q,T_q]$, extending $\Phi$ by
$x_0\mapsto x_0$ gives the claimed isomorphism.
\end{proof}

By \eqref{eq:seven-polynomial-coordinates}, a section of
$dH+kE_q$ maps to an invariant of multidegree $(d,d+k,d)$.
Thus every invariant of multidegree $(\alpha,\gamma,d)$ on $x_0\ne0$
has a unique expression
\begin{equation}\label{eq:seven-homogeneous}
 \frac{\Phi(F)}{x_0^{d-\alpha}},\qquad
 F\in\Cox(X_q)_{dH+(\gamma-d)E_q}.
\end{equation}
It remains to determine the order of $\Phi(F)$ along $x_0=0$.

\begin{lemma}\label{lem:boundary-orders}
For every nonzero homogeneous $F\in\Cox(X_q)$,
$\operatorname{ord}_{x_0=0}\Phi(F)=\nu_p(F)$.
\end{lemma}

\begin{proof}
The substitution \eqref{eq:seven-polynomial-coordinates} defines a
rational map $\mathbb A^7\dashrightarrow X_q$ which sends a general
point of $x_0=0$ to $p$. We show that on the weighted blow-up $X$ the
hyperplane $x_0=0$ maps dominantly onto $E_p$, and that a local equation
of $E_p$ pulls back with multiplicity one.

We may compute the order along $x_0=0$ on the subspace
$T=\{x_2=x_3=0\}$. Indeed, on $x_0=0$ with $x_1\ne0$, the first
additive factor can set $x_2=0$, and the second can then set $x_3=0$
by adding $\mu x_1$. Thus $T$ meets every orbit in this open set.
If $\Phi(F)=x_0^r G$ with $x_0\nmid G$, then $G$ is invariant and
nonzero on a general orbit in $x_0=0$. Its restriction to
$T\cap\{x_0=0\}$ is therefore nonzero, so $\Phi(F)|_T$ has the same
order $r$.

We use the chart of $X$ from the proof of Lemma~\ref{lem:marked-resolution}.
Here $\theta-1$ is a local equation of $E_p$, and
$u=(\tau-1)/(\theta-1)^3$ is a coordinate along $E_p$.
On $T$ we have $J_1=y_0x_1-x_0y_1$, $B_3=x_1^3$ and
$B_4=x_1^4-4x_0^3x_4$. Substitution in \eqref{eq:ruling-coordinates}
and \eqref{eq:cox-torus} gives
\begin{equation}\label{eq:seven-parameter-orders}
 \begin{aligned}
  \theta&=\frac{y_0B_4}{J_1 B_3}
    \equiv 1+\frac{y_1}{y_0x_1}x_0 &&\pmod{x_0^2},\\
  \tau&=\frac{B_3^4}{B_4^3}
    \equiv 1+\frac{12x_4}{x_1^4}x_0^3 &&\pmod{x_0^4}.
 \end{aligned}
\end{equation}
Thus $\theta-1$ vanishes simply at a general point of $T\cap\{x_0=0\}$,
and the quotient $u$ is regular there. To see where the lift to $X$
sends this divisor, set $x_1=y_0=y_1=1$. On the resulting line
$x_0=0$ we have $u=12x_4$. As $x_4$ varies, its image fills the affine
chart of $E_p$.

Now let $F$ have degree $dH+kE_q$, and let $f=F/(U^dT_q^k)$ be its
local representative at $p$. By definition of $e=\nu_p(F)$, the
pullback of $f$ to $X$ is $(\theta-1)^e$ times a unit at the generic
point of $E_p$. Since $T\cap\{x_0=0\}$ maps dominantly onto $E_p$,
this unit pulls back to a unit at its generic point. Hence the pullback
of $f$ has order $e$ there. Multiplication by $J_1^d y_0^k$ gives
$\Phi(F)|_T$ and preserves this order, since both $J_1$ and $y_0$ are
units there.
\end{proof}

\begin{proposition}\label{prop:cox-identification}
There is an isomorphism of graded rings $\mathcal A\simeq\Cox(X)$.
The induced isomorphism $\mathbb Z^3\to\Cl(X)$ is
\begin{equation}\label{eq:cox-grading}
 (\alpha,\gamma,d)\longmapsto dH+(\alpha-d)E_p+(\gamma-d)E_q .
\end{equation}
\end{proposition}

\begin{proof}
By Lemma~\ref{lem:weighted-linear-system}, a section of
$dH+(\gamma-d)E_q-(d-\alpha)E_p$ is given by a section
$F\in\Cox(X_q)_{dH+(\gamma-d)E_q}$ with $\nu_p(F)\ge d-\alpha$.
By Lemma~\ref{lem:boundary-orders}, the inequality $\nu_p(F)\ge d-\alpha$
holds precisely when the fraction $\Phi(F)/x_0^{d-\alpha}$ in
\eqref{eq:seven-homogeneous} is a polynomial. Sending the section
represented by $F$ to this fraction gives a bijection in each degree.
The canonical section of $E_p$ goes to $x_0$, and multiplication of
sections agrees with multiplication of the fractions.
\end{proof}

\subsection{The action of $\Ga^2$ on six variables}\label{sec:six-cox}

Use homogeneous coordinates $[U:V:W]$ of weights $3,4,5$ on
$\mathbb P(3,4,5)$, so its Cox ring is $\mathbb C[U,V,W]$.
Give $x_j$ bidegree $(1,j)$. As in the proof of
Lemma~\ref{lem:localized-kernel}, every orbit on $x_0\ne0$ meets
$x_1=x_2=0$ exactly once. Use the same invariants $B_3,B_4$ as in
\S\ref{sec:seven-cox}. Let $x'_5$ be the pullback of $x_5$ by the
projection to the slice and put $B_5=5x_0^4x'_5$. Substitution gives
\[
 B_5=x_1^5-5x_0x_1^3x_2+5x_0^2(x_1^2x_3+x_1x_2^2)
      -5x_0^3(x_1x_4+x_2x_3)+5x_0^4x_5 .
\]
On the slice, $B_3,B_4,B_5$ are $3x_0^2x_3,-4x_0^3x_4,5x_0^4x_5$,
so they freely generate $\widetilde{\mathcal A}[x_0^{-1}]$ over
$\mathbb C[x_0^{\pm1}]$. Since $B_j$ has bidegree $(j,j)$, every
invariant of bidegree $(n,d)$ on $x_0\ne0$ has a unique expression
\begin{equation}\label{eq:six-homogeneous}
 \frac{F(B_3,B_4,B_5)}{x_0^{d-n}},\qquad F\in\mathbb C[U,V,W]_d .
\end{equation}

To find the order of the numerator along $x_0=0$, we may set
$x_2=x_3=0$ as in the proof of Lemma~\ref{lem:boundary-orders}.
We may also set $x_1=1$ by homogeneity, since $x_1\ne0$ at a general
point of this hyperplane. Writing $t=x_0$, we obtain
\[
 (B_3,B_4,B_5)=(1,\,1-4t^3x_4,\,1-5t^3x_4+5t^4x_5).
\]
At $t=0$ this gives $[1:1:1]$. Substitution in the two local
parameters defining $\tilde X$ gives
\begin{equation}\label{eq:six-parameter-orders}
 a=\frac{V^2}{UW}-1=-3x_4t^3+O(t^4),\qquad
 b=\frac{V^5}{W^4}-1=-20x_5t^4+O(t^5).
\end{equation}
The rational section $\sigma=V/U$ of degree one is regular and
nonvanishing at $[1:1:1]$. For $F\ne0$, the order of $F/\sigma^d$ along
the exceptional divisor $E$ is the least $(3,4)$-weight $e$ in its
expansion in $a,b$. After substitution, the coefficient of $t^e$
is the sum of the terms of weight $e$ evaluated at $(-3x_4,-20x_5)$
by \eqref{eq:six-parameter-orders}. This coefficient is nonzero since
$x_4,x_5$ vary independently. Thus $F(B_3,B_4,B_5)$ also has order $e$
along $x_0=0$.

It follows that \eqref{eq:six-homogeneous} is polynomial precisely
when the pullback of $F$ vanishes to order at least $d-n$ along $E$.
By Lemma~\ref{lem:weighted-linear-system}, these forms represent the
sections of $dH+(n-d)E$ on $\tilde X$. Sending each section to
\eqref{eq:six-homogeneous} respects multiplication and sends the
canonical section of $E$ to $x_0$. This gives the claimed isomorphism
in every bidegree.

\begin{proof}[The effective cone of $\tilde X$ under Conjecture~\ref{conj:six-vanishing}]
Every irreducible curve on $\tilde X$ other than $E$ is the strict
transform of a curve of positive weighted degree $d$. Its class is
$dH-mE$, where $m$ is the order of vanishing along $E$ of the pullback
of a defining form. If \eqref{eq:six-vanishing} holds, then $m\le d/\sqrt5$.

Conversely, fix a rational number $0<t<1/\sqrt5$ and take $d$ divisible
by its denominator. For each $0\le k\le d/5$ there are
$(d-5k)/12+O(1)$ nonnegative solutions of $3i+4j=d-5k$. Summing over $k$
gives $d^2/120+O(d)$ monomials $U^iV^jW^k$ of weighted degree $d$.
Order at least $m=td$ along $E$ requires the coefficients of $a^ib^j$
with $3i+4j<m$ to vanish, giving at most $m^2/24+O(m)$ linear conditions.
Since $t^2/24<1/120$, a nonzero form satisfies them for all sufficiently
large such $d$. Thus $H-tE$ has an effective multiple. Taking
$t\to1/\sqrt5$ from below shows that $E$ and $H-E/\sqrt5$ span the closed
effective cone. In the basis $H,E$ of Lemma~\ref{lem:weighted-linear-system},
the second ray is irrational. Here $\Cl(\tilde X)_{\mathbb Q}=N^1(\tilde X)_{\mathbb Q}$
because $\tilde X$ is rational with quotient singularities.
Finite homogeneous generators of the Cox ring would span the closed
effective cone by their degrees, so both rays would be rational.
\end{proof}

\section{Linear actions in dimension at most five}\label{sec:small-actions}

\begin{theorem}\label{thm:small-actions}
Let $V$ be a complex vector space of dimension at most five. For every
algebraic representation of $\Ga^2$ on $V$, the algebra of invariants
$\mathbb C[V]^{\Ga^2}$ is finitely generated.
\end{theorem}

\begin{proof}
We may assume $\dim V=5$ by adjoining summands with trivial action and then setting
their coordinates equal to zero. Put $W=V^*$ and $R=\operatorname{Sym}W=\mathbb C[V]$.

The Lie algebra of $\Ga^2$ acts on $W$ through a space $\Lambda$ of commuting
nilpotent endomorphisms. We write $D_T$ for the derivation of $R$
induced by $T\in\Lambda$. If $\dim\Lambda\le1$, finite generation follows
from Weitzenb\"ock's theorem \cite[\S5, Satz~2]{W}.

Suppose that $\Lambda$ has a basis $E,T$ with $E$ of rank one or two.
Put $K=\ker E$. If $E$ has rank one, choose $y\in W\setminus K$.
Then $R=(\operatorname{Sym}K)[y]$, and $D_E=(Ey)\,\partial/\partial y$
because $E$ vanishes on~$K$. Since $Ey\ne0$, we have
$\ker D_E=\operatorname{Sym}K$. In rank two, the Jordan type of $E$ is
$(3,1,1)$ or $(2,2,1)$. The classical calculations for one binary
quadratic form and for two binary linear forms give
$\ker D_E=(\operatorname{Sym}K)[q]$ with one quadratic generator $q$
\cite[Theorems~3 and~4]{Bedratyuk}. In~either case $\ker D_E$ is a
polynomial ring in four variables. Since $T$ preserves $K$ and is nilpotent,
we can choose one of these variables in $K\cap\ker T$. Bhatwadekar and Daigle proved that a locally nilpotent
derivation of a polynomial ring in four variables fixing a coordinate
has finitely generated kernel \cite[Theorem~1]{BD}, extending the
triangular case of Daigle and Freudenburg \cite[Corollary~1.2]{DFtri}.
Applying their theorem to $D_T|_{\ker D_E}$ gives finite generation
of $R^{\Ga^2}$.

It remains to consider pencils $\Lambda$ in which every nonzero
endomorphism has rank at least three. Lemma~\ref{lem:small-pencil}
reduces them to two cases. Proposition~\ref{prop:small-four} gives the
invariant ring in both cases.
\end{proof}

\begin{lemma}\label{lem:small-pencil}
If every nonzero element of the pencil $\Lambda$ has rank at least three,
then, in a suitable basis of $W$,
\begin{equation}\label{eq:small-regular}
 \Lambda=\langle N,N^2+\lambda N^4\rangle,\qquad \lambda\in\{0,1\},
\end{equation}
where $N$ is a single nilpotent Jordan block.
\end{lemma}

\begin{proof}
Choose a basis $S,T$ of $\Lambda$. By Gerstenhaber's theorem on two
commuting matrices \cite[Ch.~II]{Gerstenhaber}, the algebra
$\mathbb C[S,T]$ has dimension at most $\dim W=5$. Thus the six
elements $1,S,T,S^2,ST,T^2$ satisfy a nontrivial linear relation.
Its constant term vanishes because $S,T$ are simultaneously strictly
upper triangular in a suitable basis. Its quadratic part is nonzero
because $S,T$ are linearly independent. Factoring this binary quadratic
over $\mathbb C$ gives $AB=C$ for some $A,B,C\in\Lambda$ with $A,B\ne0$.

Suppose every nonzero member of $\Lambda$ has rank three. Since $A$
commutes with $B$, it acts on the three-dimensional space $\operatorname{im}B$.
The restriction of $A$ to this space is nilpotent and nonzero, since
$\dim\ker A=2$. Thus $AB$ has rank one or two, whereas $C$ has rank
zero or three. Thus $AB\ne C$. This contradiction proves that $\Lambda$ contains an
endomorphism $N$ of rank four.

The Jordan form of $N$ is a single block, so every endomorphism
commuting with $N$ is a polynomial in $N$
\cite[Corollary~6.15]{FreudLND}. Choose $Q$ so that $N,Q$ form a
basis of $\Lambda$. Since $Q$ is nilpotent and $N^5=0$, we can write
$Q=a_1N+a_2N^2+a_3N^3+a_4N^4$. The endomorphism $Q-a_1N$ is a
nonzero member of $\Lambda$, so it has rank at least three. If $a_2=0$,
its image would lie in the two-dimensional space $\operatorname{im}N^3$.
Thus $a_2\ne0$, and replacing $Q$ by $P=(Q-a_1N)/a_2$ gives a basis
$N,P$ of $\Lambda$ with $P=N^2+bN^3+cN^4$.

To remove the cubic term, put $M=N+(b/2)P$. Then
$M^2\equiv N^2+bN^3\pmod{N^4}$ and $M^4=N^4\ne0$.
Thus $M$ also has a single Jordan block and $P=M^2+\lambda M^4$
for some $\lambda\in\mathbb C$. Replacing $M,P$ by $aM,a^2P$
replaces $\lambda$ by $\lambda/a^2$, giving \eqref{eq:small-regular}.
\end{proof}

\begin{proposition}\label{prop:small-four}
For either pencil in \eqref{eq:small-regular}, the invariant ring
is generated by four elements $x_0,P,Q,\Delta$ of degrees $1,3,4,9$,
with the single relation
\begin{equation}\label{eq:small-relation}
 x_0^3\Delta=P^4+Q^3+6\lambda x_0^2P^2Q.
\end{equation}
\end{proposition}

\begin{proof}
Choose a basis $x_0,\ldots,x_4$ of $W$ with $Nx_0=0$ and
$Nx_i=x_{i-1}$ for $1\le i\le4$. As in \S\ref{sec:seven-cox}, every
orbit with $x_0\ne0$ meets the slice $x_1=x_2=0$ in a unique point. Let
$x'_3,x'_4$ be the values of $x_3,x_4$ at this point. Then
$P=3x_0^2x'_3$ and $Q=4x_0^3x'_4$ are constant on each orbit.
On the slice we can recover $x_3=P/(3x_0^2)$ and $x_4=Q/(4x_0^3)$
because $x_0\ne0$. Thus the coordinate ring of the slice, and hence
the invariant ring on $x_0\ne0$, is $\mathbb C[x_0^{\pm1},P,Q]$.

To express $P,Q$ in the original coordinates, write the group element
taking a point to the slice as $\exp(sN+t(N^2+\lambda N^4))$.
As in \S\ref{sec:seven-cox}, $t=x_1^2/(2x_0^2)-x_2/x_0$.
The factor $\exp(t\lambda N^4)$ fixes $x_0,\ldots,x_3$ and sends
$x_4$ to $x_4+t\lambda x_0$. Thus the formulas for $B_3,B_4$ in
\S\ref{sec:seven-cox} give
\[
 P=B_3,\qquad Q=-B_4+2\lambda x_0^2(x_1^2-2x_0x_2).
\]
In particular, $P$ and $Q$ are polynomial invariants.

Put $G=P^4+Q^3+6\lambda x_0^2P^2Q$. To find the largest power of
$x_0$ dividing $G$, write $G=x_0^eH$ with $x_0\nmid H$. Then $H$ is
invariant and is nonzero at a general point of $x_0=0$. The orbit of
such a point meets $x_2=x_3=0$, as in the proof of
Lemma~\ref{lem:boundary-orders}, since $N^4$ kills $x_0,\ldots,x_3$.
Thus $e$ is also the order of $G$ along $x_0=0$ after setting
$x_2=x_3=0$. With this substitution,
$P=x_1^3$ and $Q=-x_1^4+2\lambda x_0^2x_1^2+4x_0^3x_4$, so
$G\equiv12x_0^3x_1^8x_4\pmod{x_0^4}$. Hence $e=3$, and
$\Delta=G/x_0^3$ is a polynomial invariant of degree nine. On
$x_0=x_2=x_3=0$ it restricts to $12x_1^8x_4$.

By the calculation on $x_0\ne0$, every invariant there is a polynomial
in $P,Q$ with coefficients in $\mathbb C[x_0^{\pm1}]$. Using
\eqref{eq:small-relation} to replace $P^4$, we can write it as a sum
of monomials $P^iQ^j\Delta^k$ with $0\le i<4$ and Laurent polynomial
coefficients in $x_0$. On $x_0=x_2=x_3=0$ these monomials restrict
to nonzero multiples of $x_1^{3i+4j+8k}x_4^k$. To see that they are distinct, note that
the exponent of $x_4$ gives $k$, and the exponent of $x_1$ modulo
four gives $3i$ modulo four, which determines $i$. The exponent of
$x_1$ then determines $j$.

If some coefficient is nonzero, factor out the smallest power of $x_0$
occurring in the coefficients. The remaining sum has polynomial
coefficients, at least one with nonzero constant term. Its restriction
to $x_0=x_2=x_3=0$ is nonzero by the linear independence of the
restricted monomials. Thus the smallest exponent is exactly the order
of the sum along $x_0=0$. For a polynomial invariant this exponent is
nonnegative, so all coefficients lie in $\mathbb C[x_0]$. This proves
generation. It also proves that a relation reduced to powers $P^i$
with $i<4$ has all its coefficients equal to zero, so \eqref{eq:small-relation}
generates the ideal of relations.
\end{proof}

\raggedbottom

\end{document}